\documentclass[11pt]{amsart}
\usepackage[T1]{fontenc}
\usepackage{lmodern}
\usepackage{amsmath,amssymb,amsthm,mathtools}
\usepackage[margin=26mm]{geometry}
\usepackage{microtype}
\usepackage[hidelinks]{hyperref}

\newtheorem{theorem}{Theorem}[section]
\newtheorem{proposition}[theorem]{Proposition}
\newtheorem{corollary}[theorem]{Corollary}
\newtheorem{lemma}[theorem]{Lemma}
\newtheorem{example}[theorem]{Example}
\newtheorem*{remark}{Remark}
\newcommand{\R}{\mathbb R}
\newcommand{\Z}{\mathbb Z}
\newcommand{\cI}{\mathcal I}

\newcommand{\cJ}{\mathcal J}
\newcommand{\B}{\mathcal B}

\DeclareMathOperator{\Var}{Var}

\title[Multipliers and Littlewood--Paley inequalities]
{Marcinkiewicz-type multiplier theorems and
Littlewood--Paley inequalities for partitions
with prescribed interval lengths}

\author{Sebastian Kr\'ol}
\address{S. Kr\'ol, Faculty of Mathematics and Computer Science, Adam Mickiewicz University in
Pozna{\'n}, Uniwersytetu Pozna{\'n}skiego 4, 61-614 Pozna{\'n}, Poland}
\email{sebastian.krol@amu.edu.pl}



\date{\today}

\begin{document}

\begin{abstract}
Given a partition of the real line into bounded intervals,
we characterize when the two-sided weighted Littlewood--Paley
inequalities hold for every partition with the same interval
lengths, for all $1<p<\infty$ and all Muckenhoupt weights
$w\in A_p$.
The criterion is that the number of intervals with lengths
in $[h,2h)$ be uniformly bounded over $h>0$.
If this condition fails, there exists a partition with the
same interval lengths for which the Littlewood--Paley property
holds only at $p=2$.
The periodic counterpart of this result provides an affirmative
answer to a conjecture of Hare and Klemes.
Under the same condition, we extend the classical Marcinkiewicz
multiplier theorem and its weighted form due to Kurtz.
For symbols of uniformly bounded quadratic variation, we obtain
multiplier bounds on every unweighted $L^p$, $1<p<\infty$,
and on weighted $L^p$ for $2\le p<\infty$ and $w\in A_{p/2}$,
including $p=2$ with $w\in A_1$.
For symbols of uniformly bounded $s$-variation and power
weights $|x|^\alpha\in A_p$, we determine the exact range
of parameters $(p,s,\alpha)$ for which the corresponding
multiplier inclusion holds, and establish failure of strong
type boundedness on the boundary of this range within
the class of $A_p$ weights.
\end{abstract}

\maketitle

\section{Statement of results}\label{sec:statements}
This paper continues the line of research initiated
by Marcinkiewicz in his seminal paper \cite{Marcinkiewicz}
on multipliers of Fourier series.
The hypotheses of the classical Marcinkiewicz multiplier
theorem and its extensions, including the weighted ones
\cite{Kurtz,CRS,BG,Krol}, concern the variation of the
multiplier symbol on the intervals of the dyadic partition
$\mathcal D:=\{\pm[2^k,2^{k+1}):k\in\Z\}$
of the real line $\R$.
Our aim is to extend these multiplier theorems to
a broader class of partitions of $\R$.
We characterize those partitions for which the Littlewood--Paley
inequalities hold regardless of the arrangement of the intervals.
For power weights we also determine
the precise range of exponents for the multiplier inclusions.
To state our main results, we first introduce classes
of functions of bounded $q$-variation relative to
an arbitrary partition.

By a partition $\cI$ of $\R$ we mean a family of intervals of positive length with pairwise disjoint interiors whose union has full measure in $\R$.
For $1\le q<\infty$, the $q$-variation of a function $m$ on an interval $I$ is defined by
$$
 v_q(m;I)=\sup_{\substack{N\ge1\\ t_0<\cdots<t_N,\ t_j\in I^\circ}}\left(\sum_{j=1}^N |m(t_j)-m(t_{j-1})|^q\right)^{1/q}.
$$   
We write $V_q(\cI)=V_q(\R;\cI)$ for the space of essentially bounded
measurable functions $m:\R\to\mathbb C$ admitting a representative
of uniformly bounded $q$-variation on the intervals of $\cI$.
We equip this space with the norm
$$
 \|m\|_{V_q(\cI)}=\|m\|_\infty + \inf_{h=m\ {\rm a.e.}}\sup_{I\in\cI} v_q(h;I). 
$$
In particular, every bounded function which is constant on the interior of each interval of $\cI$ belongs to $V_q(\cI)$ for every $1\le q<\infty$.

For $1<p<\infty$ and a Muckenhoupt weight $w\in A_p(\R)$, let
$\mathcal M_p(\R,w)$ denote the space of essentially bounded
measurable functions $m:\R\to\mathbb C$ for which the operator
$T_m f=(m\widehat f)^\vee$, initially defined on Schwartz
functions, extends to a bounded operator on $L^p(\R,w\,dx)$.
We refer to $m$ as the symbol of the Fourier multiplier $T_m$.
We equip this space with the norm
$$
 \|m\|_{\mathcal M_p(\R,w)}=\|T_m\|_{L^p(w)\to L^p(w)}
$$
and omit $w$ from the notation when $w=1$. Both $L^p(w)$ and
$L^p(\R,w)$ denote $L^p(\R,w\,dx)$.
Throughout, we use the Fourier transform with kernel
$e^{-2\pi ix\xi}$, i.e.,
$$
\widehat f(\xi)=\int_{\R} f(x)e^{-2\pi ix\xi}\,dx
\qquad(f\in L^1(\R)).
$$
We write $g^\vee$ for the inverse Fourier transform of $g$.
Recall that a weight $w$ belongs to the Muckenhoupt class $A_p(\R)$,
$1<p<\infty$, if
$$
 [w]_{A_p}:=\sup_Q\langle w\rangle_Q \langle w^{1-p'}\rangle_Q^{p-1}<\infty,
$$
where primes on exponents denote conjugate exponents, so that $p'=p/(p-1)$, $\langle h\rangle_Q:=|Q|^{-1}\int_Q h$,
and the supremum is taken over all bounded intervals $Q$ of positive
length. For $p=1$, the corresponding condition is
$$
 [w]_{A_1}:=\sup_Q
 \frac{\langle w\rangle_Q}{\operatorname*{ess\,inf}_Q w}<\infty.
$$

The classical Marcinkiewicz multiplier theorem on the real line
asserts that
$$
 V_1(\mathcal D)\subseteq\mathcal M_p(\R),\qquad 1<p<\infty,
$$
see \cite{EG}. Its weighted counterpart, due to Kurtz
\cite[Theorem~2]{Kurtz}, asserts that
$V_1(\mathcal D)\subseteq\mathcal M_p(\R,w)$ for every
$1<p<\infty$ and $w\in A_p(\R)$.

For a partition $\cI$ of $\R$ into bounded intervals,
our geometric assumption is
\begin{equation}\label{eq:lengths}
 B(\cI):=\sup_{h>0}
 \#\{I\in\cI:h\le |I|<2h\}<\infty.
\end{equation}
This condition is satisfied, in particular, if the
distinct interval lengths form a lacunary sequence,
that is, for some $\lambda>1$,
$$
 \max\{|I|,|J|\}\ge\lambda\min\{|I|,|J|\}
 \qquad(I,J\in\cI,\ |I|\ne|J|),
$$
and each length occurs at most $M$ times, for some
positive integer $M$.
Indeed, if $\ell_1<\cdots<\ell_k$ are distinct
interval lengths in $[h,2h)$, then
$\lambda^{k-1}h\le\ell_k<2h$, and hence
$$
 B(\cI)\le M\left\lceil\frac{\log 2}{\log\lambda}\right\rceil.
$$
If all interval lengths are integer powers of two,
$B(\cI)$ is exactly the supremum of their multiplicities.
In particular, $B(\cI)=1$ for partitions into intervals
of pairwise distinct dyadic lengths, and
$B(\mathcal D)=2$. Condition \eqref{eq:lengths} is strictly weaker than the above lacunarity and multiplicity assumptions.
For instance, a partition into intervals of lengths
$$
 8^j,\quad 8^j\left(1+\frac{1}{j+1}\right),
 \qquad j\ge1,
$$
each occurring once, satisfies $B(\cI)=2$, although
the ratios of successive distinct lengths are not
bounded away from one. Condition \eqref{eq:lengths} imposes no restriction
on the arrangement of the intervals along the real line.

\begin{theorem}\label{newkurtz}
Let $\cI$ be a partition of $\R$ into bounded intervals satisfying
\eqref{eq:lengths}. Then, for every
$1<p<\infty$ and $w\in A_p(\R)$,
$$
 V_1(\cI)\hookrightarrow\mathcal M_p(\R,w).
$$
Moreover, the norm of the embedding is bounded by a constant
depending only on $p$, $w$ and $B(\cI)$.
\end{theorem}

For the dyadic decomposition $\mathcal D$, Coifman, Rubio de Francia
and Semmes showed that the assumption of bounded variation in the
Marcinkiewicz multiplier theorem can be relaxed to that of bounded
quadratic variation without restricting the range of $p$.
More generally, they proved that, for $2\le q<\infty$,
$$
 V_q(\mathcal D)\subseteq\mathcal M_p(\R)
 \qquad\text{whenever}\qquad
 \left|\frac1p-\frac12\right|<\frac1q.
$$
They also established a weighted multiplier estimate on
$L^2(\R,w\,dx)$ for every $w\in A_1(\R)$ for symbols in the class
$R_2(\mathcal D)$, defined in terms of step functions on the dyadic
intervals whose coefficients have $\ell^2$-norm at most one;
see \cite[Th\'eor\`eme~1 and Lemme~5]{CRS}.

Subsequently, Berkson and Gillespie proved that, for every
$2\le p<\infty$ and $w\in A_{p/2}(\R)$, there exists $q_0>2$,
depending only on $p$ and $[w]_{A_{p/2}}$, such that
$1/q_0>|1/2-1/p|$ and
$$
 V_q(\mathcal D)\subseteq\mathcal M_p(\R,w),
 \qquad 1\le q<q_0;
$$
see \cite[Theorem~1.2]{BG}. We refer to
\cite[Theorems~1, 3 and~4]{Krol} for a discussion of these results.

In \cite[Theorem~A]{Krol}, the author established weighted multiplier
estimates for the classes $V_q(\mathcal D)$ for $1<q\le2$
and obtained a sufficient condition for the corresponding estimates
when $q>2$, in terms of the reverse H\"older exponent of the weight.
Recall that a weight $w$ belongs to the reverse H\"older class $RH_t$,
$1<t<\infty$, if
$$
 \langle w^t\rangle_Q^{1/t}\le C\langle w\rangle_Q
$$
for some constant $C$ independent of $Q$. We set
$$
 s_w:=\sup\{t>1:w\in RH_t\}.
$$
The following theorem extends the results of
\cite[Theorem~A]{Krol} to partitions satisfying \eqref{eq:lengths}.

\begin{theorem}\label{newkrol}
Let $\cI$ be as in Theorem~\ref{newkurtz}. Then
$$
 V_q(\cI)\hookrightarrow\mathcal M_p(\R,w)
$$
in each of the following cases:
\begin{enumerate}
\item[\textup{(i)}]
$1<q\le2$, $q\le p<\infty$, and $w\in A_{p/q}(\R)$;
\item[\textup{(ii)}]
$2<q<\infty$, $2\le p<1/\beta_q$, $w\in A_{p/2}(\R)$,
and $s_w>(1-p\beta_q)^{-1}$, where $\beta_q:=1/2-1/q$.
\end{enumerate}
Moreover, in both cases the norm of the embedding is bounded
by a constant depending only on $p$, $q$, $w$ and $B(\cI)$.
\end{theorem}

In particular, Theorem~\ref{newkrol} yields
$$
 V_2(\cI)\hookrightarrow\mathcal M_p(\R,w)
 \qquad (2\le p<\infty,\ w\in A_{p/2}(\R)),
$$
including the case $p=2$ with $w\in A_1(\R)$.
By duality, the embedding also holds for $1<p<2$ and weights $w$
such that $w^{1-p'}\in A_{p'/2}(\R)$, since
$T_m^*=T_{\overline m}$ and complex conjugation preserves variation.
In particular, in the unweighted case we obtain
$$
 V_2(\cI)\hookrightarrow\mathcal M_p(\R),
 \qquad 1<p<\infty.
$$
Finally, for $q>2$ and $p=2$, the assumptions in \textup{(ii)}
reduce to $w\in A_1(\R)$ and $s_w>q/2$.

More generally, combining Theorem~\ref{newkrol} with
a duality argument, we extend the multiplier theorem
of Coifman, Rubio de Francia and Semmes to partitions
satisfying \eqref{eq:lengths}, with the full range of
exponents of the original theorem:
$$
 V_q(\cI)\hookrightarrow\mathcal M_p(\R)
 \qquad\text{for}\qquad
 2\le q<\infty,\quad
 \left|\frac1p-\frac12\right|<\frac1q.
$$

The proofs of Theorems~\ref{newkurtz} and~\ref{newkrol}
rely on a weighted Littlewood--Paley inequality for the
partitions under consideration. This inequality is also
of independent interest; in particular, its periodic
counterpart settles a conjecture of Hare and Klemes
\cite{HK95}.

For an interval $I$, let $S_I f=(\mathbf1_I\widehat f)^\vee$,
and for a family $\cI$ of intervals with pairwise disjoint
interiors, define the associated square function by
$$
 S^{\cI}f=\left(\sum_{I\in\cI}|S_I f|^2\right)^{1/2}.
$$
Rubio de Francia \cite[Theorem~6.1]{Rubio} proved that,
for an arbitrary such family $\cI$, the square function
$S^{\cI}$ is bounded on $L^p(\R,w\,dx)$ for every
$2<p<\infty$ and $w\in A_{p/2}(\R)$.
For the classical dyadic decomposition $\mathcal D$,
Kurtz's weighted Littlewood--Paley theorem
\cite[Theorem~1]{Kurtz} gives a two-sided estimate
for every $1<p<\infty$ and $w\in A_p(\R)$.
The following theorem extends the latter result to
partitions satisfying \eqref{eq:lengths} and plays
a key role in establishing our multiplier theorems
under the same weight hypotheses as in the classical
dyadic setting.

\begin{theorem}\label{dyadicweighted}
Let $\cI$ be a partition of $\R$ into bounded intervals
satisfying \eqref{eq:lengths}.
Then, for every $1<p<\infty$ and $w\in A_p(\R)$,
there exists a constant $C=C(p,B(\cI),[w]_{A_p})$
such that
\begin{equation}\label{weightedLP}
 C^{-1}\|f\|_{p,w}
 \le \|S^{\cI}f\|_{p,w}
 \le C\|f\|_{p,w}
 \qquad(f\in L^p(\R,w\,dx)),
\end{equation}
where $\|f\|_{p,w}=(\int_\R |f|^p w)^{1/p}$.
\end{theorem}
In particular, taking $w=1$ in \eqref{weightedLP},
we obtain the following extension of the classical
Littlewood--Paley theorem:
\begin{equation}\label{eq:lacunary-line}
 C_{p,B(\cI)}^{-1}\|f\|_{L^p(\R)}
 \le \|S^{\cI}f\|_{L^p(\R)}
 \le C_{p,B(\cI)}\|f\|_{L^p(\R)}
 \qquad(1<p<\infty).
\end{equation}

For $1<p<\infty$, we say that a partition $\cI$ of $\R$
has the Littlewood--Paley property $\mathrm{LP}(p)$
if
$$
 \|S^{\cI}f\|_{L^p(\R)}\simeq\|f\|_{L^p(\R)}
 \qquad(f\in L^p(\R)).
$$
Thus, every partition satisfying \eqref{eq:lengths}
has the property $\mathrm{LP}(p)$ for all $1<p<\infty$.

The periodic counterpart of \eqref{eq:lacunary-line} gives an
affirmative answer to a conjecture of Hare and Klemes
\cite[Abstract]{HK95}. For partitions of $\Z$ into finite
blocks of consecutive integers, indexed in order of
increasing cardinality $\ell_j$, they established the
Littlewood--Paley inequality for every $1<p<\infty$
under the assumption that $\ell_{j+1}/\ell_j\to\infty$,
and conjectured that the weaker condition
$\inf_j\ell_{j+1}/\ell_j>1$ would suffice.
The following proposition is obtained from
\eqref{eq:lacunary-line} by a transference argument.

\begin{proposition}\label{prop:lacunary-torus}
Let $\mathcal B$ be a partition of $\Z$ into finite blocks of
consecutive integers such that
$$
 B(\mathcal B):=\sup_{h>0}\#\{Q\in\mathcal B:h\le\#Q<2h\}<\infty.
$$
Set
$$
 P_Q f(x)=\sum_{m\in Q}\widehat f(m)e(mx)
 \qquad(Q\in\mathcal B)
$$
and
$$
 S^{\mathcal B}_{\mathbb T}f(x)
 =\left(\sum_{Q\in\mathcal B}|P_Qf(x)|^2\right)^{1/2},
$$
where $e(x)=\exp(2\pi ix)$ and
$\widehat f(m)=\int_{\mathbb T}f(x)e(-mx)\,dx$
with respect to normalized Haar measure on $\mathbb T=\R/\Z$.
Then, for every $1<p<\infty$, with the same constant
$C_{p,B(\mathcal B)}$ as in \eqref{eq:lacunary-line},
\begin{equation}\label{eq:lacunary-torus}
 C_{p,B(\mathcal B)}^{-1}\|f\|_{L^p(\mathbb T)}
 \le \|S^{\mathcal B}_{\mathbb T}f\|_{L^p(\mathbb T)}
 \le C_{p,B(\mathcal B)}\|f\|_{L^p(\mathbb T)}
 \qquad(f\in L^p(\mathbb T)).
\end{equation}
\end{proposition}

We allow partitions whose endpoints have accumulation
points. We say that two partitions $\cI$ and $\cJ$ of
$\R$ have the same interval lengths if there exists
a bijection $\varphi:\cI\to\cJ$ such that
$$
 |\varphi(I)|=|I|\qquad(I\in\cI).
$$
Clearly, in this case $B(\cJ)=B(\cI)$.

\begin{theorem}\label{thm:allorders}
Let $\cI$ be a partition of $\R$ into bounded intervals.
The following conditions are equivalent:
\begin{enumerate}
\item[\textup{(i)}]
$B(\cI)<\infty$.

\item[\textup{(ii)}]
Every partition $\cJ$ of $\R$ with the same interval
lengths as $\cI$ satisfies the two-sided weighted
Littlewood--Paley inequalities \eqref{weightedLP}
for every $1<p<\infty$ and every $w\in A_p(\R)$,
with constants independent of $\cJ$.

\item[\textup{(iii)}]
For every partition $\cJ$ of $\R$ with the same
interval lengths as $\cI$, there exists $q\in(1,2)$
such that $S^{\cJ}$ is bounded on $L^q(\R)$.
\end{enumerate}
Under these equivalent conditions, the multiplier
inclusions of Theorems~\ref{newkurtz} and~\ref{newkrol}
hold for every such $\cJ$ in the stated ranges of
exponents and classes of weights, with constants
independent of $\cJ$.

If $B(\cI)=\infty$, there exists a locally finite
partition $\cJ$ with the same interval lengths as
$\cI$ for which $S^{\cJ}$ is unbounded on $L^q(\R)$
for every $1<q<2$. In particular, $\cJ$ has the
Littlewood--Paley property $\mathrm{LP}(p)$ only
at $p=2$.

If all interval lengths of $\cI$ are integers,
condition \textup{(i)} is also equivalent to the
validity of the unweighted periodic Littlewood--Paley
inequalities for every $1<p<\infty$ and every
partition $\mathcal B$ of $\Z$ into finite blocks of
consecutive integers for which there exists
a bijection $\varphi:\cI\to\B$ satisfying
$$
 \#\varphi(I)=|I|\qquad(I\in\cI).
$$
\end{theorem}

Note that in condition \textup{(iii)} both the
exponent $q$ and the norm of $S^{\cJ}$ on $L^q(\R)$
may depend on the partition $\cJ$.

For power weights, we can also characterize the multiplier
inclusion for the entire class $V_s(\cI)$.
Kurtz and Wheeden \cite[Theorem~3]{KW} obtained multiplier
estimates for power weights under annular integrability
assumptions on derivatives of the symbol.
Here the regularity assumption is uniformly bounded
$s$-variation on the intervals of $\cI$.
We establish the characterization for an arbitrary fixed
partition, without assuming \eqref{eq:lengths}.
Write $w_\alpha(x):=|x|^\alpha$.

\begin{theorem}\label{thm:power}
Let $\cI$ be a partition of $\R$ into bounded intervals,
let $1<p<\infty$, $-1<\alpha<p-1$, and put
$\sigma=w_\alpha^{1-p'}$.
For $1<s<\infty$, the inclusion
$$
 V_s(\cI)\hookrightarrow\mathcal M_p(\R,w_\alpha)
$$
holds if and only if $S^{\cI}$ is bounded on both
$L^p(\R,w_\alpha)$ and $L^{p'}(\R,\sigma)$ and
\begin{equation}\label{eq:powerregion}
 \max\left\{
 \left|\frac1p-\frac12\right|,
 \left|\frac{1+\alpha}{p}-\frac12\right|,
 \frac{|\alpha|}{p}
 \right\}<\frac1s.
\end{equation}
For $s=1$, the two square function estimates alone
are necessary and sufficient.

In particular, under condition \eqref{eq:lengths},
the multiplier inclusion holds if and only if
\eqref{eq:powerregion} is satisfied for $s>1$,
and holds for every $-1<\alpha<p-1$ for $s=1$.

If $s>1$ and \eqref{eq:powerregion} fails, then
for every $I\in\cI$ there exists a symbol
$m\in V_s(\cI)$ compactly supported in $I^\circ$
such that $m\notin\mathcal M_p(\R,w_\alpha)$.
\end{theorem}

For $1<s\le2$, condition \eqref{eq:powerregion}
reduces to $|\alpha|<p/s$ within the stated $A_p$
range. For $p=2$ and $s>2$, it reduces to
$|\alpha|<2/s$. For $\alpha=0$, it gives the usual
strict range $|1/p-1/2|<1/s$.

\medskip

We now outline the proofs of the above results, beginning
with the reduction of the multiplier inclusions in
Theorems~\ref{newkurtz} and~\ref{newkrol} to the
corresponding square function estimates.

Let $1<p<\infty$, $w\in A_p(\R)$, and $\sigma=w^{1-p'}$.
Suppose that, for a partition $\cI$ of $\R$ into bounded
intervals, the square function $S^{\cI}$ is bounded both on
$L^p(\R,w\,dx)$ and on $L^{p'}(\R,\sigma\,dx)$.
Under these assumptions, Lemma~\ref{weightedtransfer} gives,
for each $1\le s<\infty$, the implication
\begin{equation}\label{implication_D_to_I}
 V_s(\mathcal D)\hookrightarrow\mathcal M_p(\R,w)
 \quad\Longrightarrow\quad
 V_s(\cI)\hookrightarrow\mathcal M_p(\R,w).
\end{equation}
For Theorem~\ref{newkurtz}, we take $s=1$ and use the
dyadic embedding of Kurtz \cite[Theorem~2]{Kurtz}.
For Theorem~\ref{newkrol}, we take $s=q$ and use the
dyadic embeddings in parts~\textup{(i)} and~\textup{(ii)}
of \cite[Theorem~A, p.~808]{Krol}, in the respective
ranges of $q$, $p$, and $w$ stated in
Theorem~\ref{newkrol}.

To see how the implication \eqref{implication_D_to_I}
follows, fix $m\in V_s(\cI)$ and a finite subfamily
$F\subset\cI$.
We translate each interval in $F$ so that the translated
intervals are contained in distinct members of
$\mathcal D$, carry each restriction $m|_I$ to the
corresponding translate, and extend the resulting
symbol $b$ by zero.
This extension introduces at most two additional jumps on
each dyadic interval, so that
$\|b\|_{V_s(\mathcal D)}\le 3\|m\|_{V_s(\cI)}$.
If $I$ is translated by $\tau_I$, the modulation
$e^{2\pi i\tau_I x}S_I f(x)$ has Fourier support
in $I+\tau_I$ up to endpoints and has the same
absolute value as $S_I f(x)$.
We form two sums of the modulated Fourier projections
of the functions in the multiplier pairing, using
the same independent signs in both sums.
By disjointness of the translated intervals, the pairing
involving $T_b$ equals the sum of the original pairings
over $I\in F$ for each choice of signs, as in
\eqref{translatedpair}. After averaging, the dyadic bound for $T_b$, Khintchine's inequality,
and the assumed square function estimates on
$L^p(\R,w\,dx)$ and $L^{p'}(\R,\sigma\,dx)$ then yield
the required multiplier bound,
$$
 \|m\|_{\mathcal M_p(\R,w)}
 \lesssim \|m\|_{V_s(\cI)},
$$
upon exhausting $\cI$ by finite subfamilies.
This argument is made precise in
Lemma~\ref{weightedtransfer}.

Thus, in the proofs of Theorems~\ref{newkurtz}
and~\ref{newkrol}, the geometric assumption
\eqref{eq:lengths} enters only through the square
function estimates of Theorem~\ref{dyadicweighted}.
The argument applies beyond the class
defined by \eqref{eq:lengths}, whenever $S^{\cI}$
is bounded on both $L^p(\R,w\,dx)$ and
$L^{p'}(\R,\sigma\,dx)$.

In the unweighted case, for every partition $\cI$ of $\R$
into bounded intervals and each fixed $1<p<2$, we have
$$
S^{\cI}:L^p(\R)\to L^p(\R)\ \text{is bounded}
\quad\Longleftrightarrow\quad
V_1(\cI)\hookrightarrow\mathcal M_p(\R)
\quad\Longleftrightarrow\quad
V_2(\cI)\hookrightarrow\mathcal M_p(\R);
$$
see Theorem~\ref{abs2}.
The necessity of the square function estimate follows
already from uniform multiplier bounds for the
characteristic functions of finite unions of intervals
of $\cI$.
For ordinary variation, the Stieltjes representation
reduces the multiplier pairing to estimates involving
one terminal subinterval of each $I\in\cI$.
For quadratic variation, we approximate the symbol
by step functions and establish square function
estimates for refinements of $\cI$ into at most $N$
subintervals per interval, with a bound of order
$N^{\alpha_p}$ for some $\alpha_p<1/2$.
Combined with Rubio de Francia's inequality at the
dual exponent, these estimates yield the required
multiplier bound.

In contrast to the unweighted case, the embeddings
$$
V_1(\cI)\hookrightarrow\mathcal M_p(\R,w)
\qquad\text{and}\qquad
V_2(\cI)\hookrightarrow\mathcal M_p(\R,w)
$$
are not equivalent in general, even for the classical
dyadic decomposition $\cI=\mathcal D$. For instance,
Theorem~\ref{thm:power} gives $-1<\alpha<2$ for $V_2(\mathcal D)$
at $p=4$, whereas $V_1(\mathcal D)$ admits every $-1<\alpha<3$.

The above equivalences concern multiplier inclusions
for the entire classes $V_1(\cI)$ and $V_2(\cI)$.
An individual symbol $m\in V_1(\cI)$ may be a Fourier
multiplier on $L^p(\R)$ even if the partition $\cI$
does not have the property $\mathrm{LP}(p)$.
In fact, for each $1<q<2$,
Proposition~\ref{prop:fournier-lp} provides a partition
which has the property $\mathrm{LP}(p)$ only for $p=2$,
whereas the Fourier projection onto the union of
every other interval of the partition, taken in
their order from left to right, is bounded on
$L^p(\R)$ precisely when $q<p<q'$.

\smallskip

We now turn to the main ideas of the proof of
Theorem~\ref{dyadicweighted}. The principal step is to
establish uniform moment estimates for the discretized
endpoint sets of the partitions under consideration.
More precisely, let
$$
 E=\R\setminus\bigcup_{I\in\cI}I^\circ.
$$
Thus $E$ is the closure of the set of endpoints of the intervals in $\cI$.
This closed endpoint set has measure zero, and the
intervals $I^\circ$, $I\in\cI$, are precisely the
connected components of $\R\setminus E$.

For $K\subset\Z$ and $2\le t<\infty$, let $\Lambda_t(K)$
denote the least constant in the inequality
\begin{equation}\label{constant:Lambda}
 \left\|\sum_{k\in K}c_k e(kx)\right\|_{L^t(\mathbb T)}
 \le \Lambda_t(K)
 \left(\sum_{k\in K}|c_k|^2\right)^{1/2},
\end{equation}
where the family of coefficients $(c_k)_{k\in K}$
has finite support. We put $\Lambda_t(K)=+\infty$ if no finite constant exists. Set
$$
 D_t(E):=\sup_{n\in\Z}\Lambda_t(\lfloor2^nE\rfloor),
$$
where $\lfloor 2^n E\rfloor=\{\lfloor 2^n\xi\rfloor:\xi\in E\}$.
We show that, under the assumption \eqref{eq:lengths},
\begin{equation}\label{constant:D}
 D_t(E)\le C_{B(\cI)}\sqrt{t},
 \qquad 2\le t<\infty;
\end{equation}
see Theorem~\ref{thm:lacunary-line}.

The connection between these moment estimates and
Littlewood--Paley inequalities is provided by two
results of Bakas, Ciccone, Di Plinio, Fraccaroli,
Parissis and Vitturi \cite{BCDFPV}.
For $1<r<2$, a duality argument identifies
$D_{r'}(E)$ with their multiscale Zygmund constant
$\mathcal Z^\star(L^r,E)$.
By \cite[Theorem~F]{BCDFPV}, the family of connected
components of $\R\setminus E$ has the Littlewood--Paley
property $\mathrm{LP}(p)$ for every $1<p<\infty$
if and only if $\mathcal Z^\star(L^r,E)<\infty$
for every $1<r<2$.

To obtain the weighted Littlewood--Paley inequality,
we apply the sparse domination theorem
\cite[Theorem~B]{BCDFPV} with $X=L^r$ and the constant
symbol $m\equiv 1$.
Since the connected components of $\R\setminus E$
coincide with the intervals of $\cI$ up to endpoints,
this theorem gives, for every bounded, compactly
supported function $f$, a sparse family $\mathcal S$
of intervals such that
$$
 S^{\cI}f(x)
 \le C_r\,\mathcal Z^\star(L^r,E)
 \sum_{Q\in\mathcal S}
 \langle |f|^r\rangle_Q^{1/r}\mathbf1_Q(x)
 \qquad\text{for a.e. }x\in\R.
$$
Now, given $1<p<\infty$ and $w\in A_p(\R)$, we choose
$r\in(1,\min\{2,p\})$ sufficiently close to one so that
$w\in A_{p/r}(\R)$. The weighted boundedness of the
Hardy--Littlewood maximal operator, combined with
the above sparse bound, yields the upper estimate
in \eqref{weightedLP}. The lower estimate follows
by applying the upper estimate at the dual exponent
$p'$ with the dual weight $\sigma=w^{1-p'}$ and using
the orthogonality identity \eqref{pair}.

\smallskip

The main difficulty is therefore to establish the
estimate for $D_t(E)$ uniformly with respect to the
arrangement of the intervals along the real line.
The geometric observation underlying its proof is
that, between any two distinct points of $E$, the
sum of the lengths of the intervening intervals is
comparable to the largest of these lengths, with
constants depending only on $B(\cI)$.
Using this observation, we show that, after dilating
the endpoint set and taking integer parts of its
elements, from any sufficiently large finite subset
$A$ of the resulting set we can select $2N$ distinct
points, with $N\ge c_{B(\cI)}\#A$, and arrange
them into pairs whose positive differences
$d_1<\cdots<d_N$ satisfy
$$
 d_{j+1}\ge3d_j,\qquad 1\le j<N.
$$
In particular, each $d_j$ exceeds the sum of all
preceding differences, so the $2^N$ subset sums
of these differences are pairwise distinct.
This yields a uniform estimate on the number of
signed representations, as required in Pisier's
arithmetic characterization of Sidon sets
\cite[Theorem~1]{Pisier}, and hence the desired
bound for $D_t(E)$.

Condition \eqref{eq:lengths} is used only in establishing
the estimate for $D_t(E)$. The weighted Littlewood--Paley
inequality and the multiplier inclusions may still hold
when this condition fails.
In Example~\ref{ex:perfect-partition}, we start with
a partition into intervals of pairwise distinct dyadic
lengths and split each interval at most once.
The closed endpoint set of the resulting partition contains
a nonempty perfect set, and the number of distinct
interval lengths in $[h,2h)$ is unbounded as $h$ varies
over $(0,\infty)$. Nevertheless, the weighted
Littlewood--Paley inequality and the multiplier
inclusions of Theorems~\ref{newkurtz} and~\ref{newkrol}
hold with the same ranges of exponents and classes
of weights.

The partitions considered by the author in
\cite[Remark~11, pp.~823--824]{Krol} show that the
Littlewood--Paley property $\mathrm{LP}(p)$ may fail for
every $1<p<2$ even when the lengths of successive intervals
grow rapidly. Consider, for instance, a symmetric partition
$\cI$ whose positive endpoints $a_j$ satisfy
$$
 d_{j+1}:=a_{j+1}-a_j=2^{j/\log(e+j)}.
$$
Compared with the classical dyadic lengths $2^j$, the exponent
here is smaller by a factor of $\log(e+j)$. Since
$d_{j+1}/d_j\to1$, the partition contains arbitrarily long
blocks of consecutive intervals in which the longest interval
is at most twice as long as the shortest.
Proposition~\ref{prop:slow} gives a necessary condition for
the boundedness of $S^{\cI}$ on $L^p(\R)$, $1<p<2$, in terms
of the interval lengths in each finite block of consecutive
intervals. The blocks described above violate this condition
for every $1<p<2$. Thus $S^{\cI}$ is unbounded on $L^p(\R)$
throughout this range, and Theorem~\ref{abs2} shows
that neither of the inclusions
$$
 V_1(\cI)\hookrightarrow\mathcal M_p(\R),
 \qquad
 V_2(\cI)\hookrightarrow\mathcal M_p(\R)
$$
holds for any $1<p<2$.

If $B(\cI)=\infty$, there is a locally finite partition with the same
interval lengths as $\cI$ which has $\mathrm{LP}(p)$ only at $p=2$.
Another partition with the same interval lengths may still satisfy the
weighted estimates. Example~\ref{ex:same-lengths} exhibits both
possibilities even when the lengths are pairwise distinct.

\medskip
\noindent\textit{Organization of the paper.}
In Section~\ref{sec:fixed}, we establish the unweighted
multiplier criterion for a fixed partition and prove
the weighted transference result stated in
Lemma~\ref{weightedtransfer}.
Section~\ref{sec:moments} is devoted to moment estimates
for the endpoint sets of partitions satisfying
\eqref{eq:lengths}.
In Section~\ref{sec:deduction}, we use these estimates
to prove Theorems~\ref{dyadicweighted}, \ref{newkurtz}
and~\ref{newkrol}, as well as the corresponding
Littlewood--Paley inequality on the torus
(Proposition~\ref{prop:lacunary-torus}).
We prove the power-weight criterion in Section~\ref{sec:power}.
Section~\ref{sec:examples} contains the necessity proof for
Theorem~\ref{thm:allorders} and the examples concerning the arrangement
of intervals. Appendix~\ref{app:fournier-lp} illustrates that $\mathrm{LP}(p)$
is not necessary for boundedness of an individual Fourier multiplier.

\section{Multiplier estimates for a fixed partition}
\label{sec:fixed}

In this section, we investigate the relation between
square function estimates and multiplier inclusions
for an arbitrary partition of $\R$.
In the unweighted case, we establish a common criterion
for the multiplier inclusions for ordinary and quadratic
variation. In the weighted case, we develop a transfer
argument which reduces multiplier estimates for a given
partition to the corresponding estimates for the classical
dyadic partition $\mathcal D$ and upper square function
estimates in the two dual weighted spaces.

\subsection{The common unweighted criterion}

For a partition $\cI$ of $\R$ and $1<p<\infty$, set
\begin{equation}\label{eq:union-test}
 P_p(\cI)=\sup_{\substack{F\subset\cI\\ F\ {\rm finite}}}
 \big\|S_{\bigcup_{I\in F}I}\big\|_{L^p\to L^p},
\end{equation}
where $S_E$ denotes the Fourier projection with symbol
$\mathbf1_E$.

\begin{theorem}\label{abs2}\label{abs1}
Let $\cI$ be a partition of $\R$ and let $1<q<2$.
The following conditions are equivalent:
\begin{enumerate}
\item[\textup{(i)}]
$S^{\cI}$ is bounded on $L^q(\R)$;
\item[\textup{(ii)}]
$\cI$ has the property $\mathrm{LP}(q)$;
\item[\textup{(iii)}]
$V_2(\cI)\hookrightarrow\mathcal M_q(\R)$;
\item[\textup{(iv)}]
$V_1(\cI)\hookrightarrow\mathcal M_q(\R)$;
\item[\textup{(v)}]
$P_q(\cI)<\infty$.
\end{enumerate}
Moreover, if
$$
 \|S^{\cI}f\|_q\le \mathsf{A}_q\|f\|_q
 \qquad(f\in L^q(\R)),
$$
then
$$
 V_2(\cI)\hookrightarrow\mathcal M_p(\R)
 \qquad(q\le p\le q'),
$$
where $q'=q/(q-1)$, and there exists a constant $C_q$,
depending only on $q$, such that
$$
 \sup_{q\le p\le q'}\|m\|_{\mathcal M_p(\R)}
 \le C_q \mathsf{A}_q\|m\|_{V_2(\cI)}
 \qquad(m\in V_2(\cI)).
$$
The same inclusions hold for $V_1(\cI)$, with the
same bound on their norms.
\end{theorem}

The equivalence of conditions \textup{(iii)}--\textup{(v)}
in Theorem~\ref{abs2} shows that both multiplier
inclusions can be established by testing the multiplier
estimate on indicators of finite unions of intervals
of the partition. We emphasize, however, that the
property $\mathrm{LP}(q)$ is not necessary for an
individual symbol in $V_1(\cI)$ to belong to
$\mathcal M_q(\R)$, as illustrated by
Proposition~\ref{prop:fournier-lp}.

The implication \textup{(ii)}$\Rightarrow$\textup{(iv)}
is classical and follows from Theorem~1.1 of
Sj\"ogren and Sj\"olin \cite{SS}, who also compare
the corresponding constants at each fixed exponent.
By duality and interpolation, their result also yields
$V_1(\cI)\hookrightarrow\mathcal M_p(\R)$
for every $q\le p\le q'$.
For the larger class $V_2(\cI)$, Theorem~\ref{abs2}
gives the bound $C_q\mathsf{A}_q$ for the embedding
norm throughout this range.

The main part of the proof of Theorem~\ref{abs2}
is the implication \textup{(i)}$\Rightarrow$\textup{(iii)}
together with the quantitative estimate for symbols
of bounded quadratic variation.
Our argument follows the method of Coifman, Rubio
de Francia and Semmes
\cite[Th\'eor\`eme~1 and Lemme~5]{CRS}.
For an exposition of the classical dyadic case,
see \cite[Section~4]{Lacey}.

We first establish two auxiliary estimates.
The first is a standard vector-valued estimate for
Fourier projections; cf. {\cite[Corollary 2.13, Chapter V]{GCRdF}}. The second concerns the behaviour of the square function under subdivisions of the intervals of
a partition and yields a multiplier estimate for
the corresponding step functions.

\begin{lemma}\label{cuts}
Let $\cJ$ be a countable family of intervals of $\R$. For every $1<p<\infty$,
there exists a constant $B_p$, depending only on $p$,
such that, for every $(h_J)_{J\in\cJ}\in L^p(\R;\ell^2(\cJ))$,
$$
 \left\|\left(\sum_{J\in\cJ}|S_J h_J|^2
 \right)^{1/2}\right\|_p
 \le B_p
 \left\|\left(\sum_{J\in\cJ}|h_J|^2
 \right)^{1/2}\right\|_p.
$$
\end{lemma}

\begin{proof}
It suffices to consider finite families $\cJ$, since the general case follows by monotone convergence.
By the M.~Riesz theorem and the Marcinkiewicz--Zygmund
theorem, the Hilbert transform $H$ satisfies
$$
 \left\|\left(\sum_{J\in\cJ}|Hh_J|^2
 \right)^{1/2}\right\|_p
 \le C_p
 \left\|\left(\sum_{J\in\cJ}|h_J|^2
 \right)^{1/2}\right\|_p.
$$
Since the modulation operators
$\mathrm{Mod}_t h(x)=e^{2\pi itx}h(x)$ preserve absolute values,
the same estimate holds with $Hh_J$ replaced by
$\mathrm{Mod}_{t_J}H\mathrm{Mod}_{-t_J}h_J$, uniformly in the choice
of $t_J\in\R$.

For an interval $J$ with endpoints
$-\infty\le a_J<b_J\le\infty$, we have
$$
 S_J=P_{a_J}-P_{b_J},
$$
where
$$
 P_t:=S_{(t,\infty)}=\frac12(\mathrm{Id}+i\mathrm{Mod}_tH\mathrm{Mod}_{-t})
 \qquad(t\in\R),
$$
with the conventions $P_{-\infty}=\mathrm{Id}$
and $P_{+\infty}=0$.
The assertion thus follows from the preceding
estimate and the triangle inequality in
$L^p(\R;\ell^2(\cJ))$.
\end{proof}

\begin{lemma}\label{step}
Let $1<q<2$ and let $\cI$ be a partition of $\R$.
Suppose that $\cJ$ is obtained by subdividing
each interval of $\cI$ into at most $N$ subintervals, where $N$ is a positive integer.
Then there exist constants $C_q<\infty$ and
$0<\alpha_q<1/2$, depending only on $q$, such that
\begin{equation}\label{eq:refined-square}
 \|S^{\cJ}f\|_q
 \le C_qN^{\alpha_q}\|S^{\cI}f\|_q
\end{equation}
for every Schwartz function $f$.

Consequently, if
$$
 \|S^{\cI}f\|_q\le \mathsf{A}_q\|f\|_q
 \qquad(f\in L^q(\R)),
$$
then every bounded measurable symbol $b$ which is
constant almost everywhere on each interval of
$\cJ$ satisfies
\begin{equation}\label{eq:step-multiplier}
 \|b\|_{\mathcal M_q(\R)}
 \le C_q\mathsf{A}_qN^{\alpha_q}\|b\|_\infty.
\end{equation}
\end{lemma}

\begin{proof}

For each $I\in\cI$, let $\cJ_I$ denote the subfamily
of $\cJ$ consisting of the subintervals of $I$.
Thus, $\cJ_I$ is a partition of $I$ into at most
$N$ subintervals.
Given a finite subfamily $F\subset\cI$, set
$$
 F_\cJ:=\{(I,J):I\in F,\ J\in\cJ_I\}.
$$
We regard $F$ and $F_\cJ$ as finite index sets
and consider the linear operator
$$
 U_F:(h_I)_{I\in F}
 \mapsto(S_Jh_I)_{(I,J)\in F_\cJ}
$$
acting from $L^p(\R;\ell^2(F))$ to
$L^p(\R;\ell^2(F_\cJ))$, $1<p<\infty$.

Note that, for any $f\in L^p(\R)$, if we set
$h_I=S_I f$ for $I\in F$, then, by the identity
$S_JS_I=S_J$ for $J\in\cJ_I$, we have
$$
 \|(h_I(x))_{I\in F}\|_{\ell^2(F)}
 =S^Ff(x),\qquad
 \|(U_Fh)(x)\|_{\ell^2(F_\cJ)}
 =S^{\bigcup_{I\in F}\cJ_I}f(x)
$$
for almost every $x\in\R$.
Thus, by exhausting $\cI$ by finite subfamilies
and applying the monotone convergence theorem,
to establish \eqref{eq:refined-square} it suffices
to show that
$$
 \|U_F\|_{L^q(\R;\ell^2(F))\to
 L^q(\R;\ell^2(F_\cJ))}
 \le C_qN^{\alpha_q}
$$
for some constants $C_q<\infty$ and
$\alpha_q\in(0,1/2)$ depending only on $q$.

Fix $r=(1+q)/2$, so that $1<r<q<2$.
Applying Lemma~\ref{cuts} to the family
$(h_I)_{(I,J)\in F_\cJ}$ and using the fact that
$\#\cJ_I\le N$ for each $I\in F$, we obtain
\begin{align*}
 \|U_Fh\|_{L^r(\R;\ell^2(F_\cJ))}
 &=
 \left\|\left(
 \sum_{(I,J)\in F_\cJ}|S_Jh_I|^2
 \right)^{1/2}\right\|_r\\
 &\le B_r
 \left\|\left(
 \sum_{(I,J)\in F_\cJ}|h_I|^2
 \right)^{1/2}\right\|_r\\
 &= B_r
 \left\|\left(
 \sum_{I\in F}\#\cJ_I\,|h_I|^2
 \right)^{1/2}\right\|_r\\
 &\le B_rN^{1/2}
 \|h\|_{L^r(\R;\ell^2(F))}.
\end{align*}

On the other hand, since for each $I\in F$
the intervals in $\cJ_I$ have pairwise disjoint
interiors, Plancherel's identity gives
\begin{align*}
 \|U_Fh\|_{L^2(\R;\ell^2(F_\cJ))}^2
 &=\sum_{(I,J)\in F_\cJ}\|S_Jh_I\|_2^2\\
 &=\sum_{I\in F}\sum_{J\in\cJ_I}
   \int_J|\widehat h_I(\xi)|^2\,d\xi\\
 &\le\sum_{I\in F}\|h_I\|_2^2\\
 &=\|h\|_{L^2(\R;\ell^2(F))}^2.
\end{align*}

Let $\theta\in(0,1)$ be determined by
$$
 \frac1q=\frac{\theta}{r}+\frac{1-\theta}{2}.
$$
By complex interpolation between the above estimates,
we obtain
$$
 \|U_F\|_{L^q(\R;\ell^2(F))\to
 L^q(\R;\ell^2(F_\cJ))}
 \le B_r^\theta N^{\theta/2}.
$$
Setting
$$
 \alpha_q:=\frac{\theta}{2}
 =\frac12\cdot
 \frac{1/q-1/2}{1/r-1/2},
$$
we have $0<\alpha_q<1/2$. Both $\alpha_q$ and $B_r^\theta$
depend only on $q$. This proves \eqref{eq:refined-square}
with constant $B_r^\theta$.

Suppose now that the upper square function estimate
for $\cI$ holds with constant $\mathsf{A}_q$. Then
\eqref{eq:refined-square} yields
$$
 \|S^{\cJ}f\|_q
 \le B_r^\theta N^{\alpha_q}\mathsf{A}_q\|f\|_q
$$
for every Schwartz function $f$.
At the dual exponent $q'>2$, Rubio de Francia's
square function inequality for arbitrary disjoint
families of intervals \cite[Theorem~1.2]{Rubio}
gives
$$
 \|S^{\cJ}g\|_{q'}
 \le R_{q'}\|g\|_{q'},
$$
where $R_{q'}$ depends only on $q'$.

Let $b$ be a bounded measurable symbol which is
constant almost everywhere on each $J\in\cJ$,
and denote its corresponding value by $b_J$.
For Schwartz functions $f,g$, Plancherel's identity
gives
$$
 \langle T_b f,g\rangle
 =\sum_{J\in\cJ}
   b_J\langle S_J f,S_J g\rangle.
$$
The series converges absolutely, since
\begin{align*}
 \sum_{J\in\cJ}
 |b_J\langle S_J f,S_J g\rangle|
 &\le \|b\|_\infty
 \left(\sum_{J\in\cJ}\|S_J f\|_2^2\right)^{1/2}
 \left(\sum_{J\in\cJ}\|S_J g\|_2^2\right)^{1/2}\\
 &=\|b\|_\infty\|f\|_2\|g\|_2.
\end{align*}
Consequently, by the Cauchy--Schwarz inequality
in $\ell^2$ and H\"older's inequality on $\R$,
\begin{align*}
 |\langle T_b f,g\rangle|
 &\le \|b\|_\infty
 \int_\R
 \left(\sum_{J\in\cJ}|S_J f(x)|^2\right)^{1/2}
 \left(\sum_{J\in\cJ}|S_J g(x)|^2\right)^{1/2}
 \,dx\\
 &\le \|b\|_\infty
       \|S^{\cJ}f\|_q
       \|S^{\cJ}g\|_{q'}\\
 &\le B_r^\theta R_{q'}\mathsf{A}_qN^{\alpha_q}\|b\|_\infty
       \|f\|_q\|g\|_{q'}.
\end{align*}
By duality and density, $T_b$ extends to a bounded
operator on $L^q(\R)$. Thus $C_q:=B_r^\theta\max\{1,R_{q'}\}$
works in both \eqref{eq:refined-square} and
\eqref{eq:step-multiplier}.
\end{proof}

\begin{proof}[Proof of Theorem~\ref{abs2}]

We first establish the implications
\textup{(i)}$\Leftrightarrow$\textup{(ii)} and
\textup{(iii)}$\Rightarrow$\textup{(iv)}
$\Rightarrow$\textup{(v)}$\Rightarrow$\textup{(i)}.

To prove \textup{(i)}$\Rightarrow$\textup{(ii)},
it suffices to establish the lower square function
estimate on $L^q(\R)$.
By orthogonality,
$$
 \langle f,g\rangle
 =\sum_{I\in\cI}\langle S_I f,S_I g\rangle
$$
for Schwartz functions $f,g$.
Since $q'>2$, Rubio de Francia's square function
inequality \cite[Theorem~1.2]{Rubio} gives
$$
 \|S^{\cI}g\|_{q'}\le R_{q'}\|g\|_{q'},
$$
where $R_{q'}$ depends only on $q'$.
Hence, by the Cauchy--Schwarz and H\"older inequalities,
$$
 |\langle f,g\rangle|
 \le \|S^{\cI}f\|_q\|S^{\cI}g\|_{q'}
 \le R_{q'}\|S^{\cI}f\|_q\|g\|_{q'}.
$$
By duality, we obtain
$$
 \|f\|_q\le R_{q'}\|S^{\cI}f\|_q
$$
for every Schwartz function $f$.
Under \textup{(i)}, this estimate extends by density
to all $f\in L^q(\R)$, yielding \textup{(ii)}.
The converse implication is immediate.

The implication \textup{(iii)}$\Rightarrow$\textup{(iv)}
follows from the inclusion
$V_1(\cI)\hookrightarrow V_2(\cI)$ and the inequality
$\|m\|_{V_2(\cI)}\le\|m\|_{V_1(\cI)}$.

To prove \textup{(iv)}$\Rightarrow$\textup{(v)},
it suffices to observe that the indicators of finite
unions of intervals of $\cI$ belong to the unit ball
of $V_1(\cI)$.

Suppose that \textup{(v)} holds.
For a finite subfamily $F\subset\cI$ and any choice
of signs $\eta=(\eta_I)_{I\in F}\in\{-1,1\}^F$,
consider the symbol
$$
 m_{\eta,F}
 =\sum_{I\in F}\eta_I\mathbf1_I.
$$
Set
$$
 E_{\eta,+}:=\bigcup\{I\in F:\eta_I=1\},
 \qquad
 E_{\eta,-}:=\bigcup\{I\in F:\eta_I=-1\}.
$$
Then, almost everywhere on $\R$,
$$
 m_{\eta,F}
 =\mathbf1_{E_{\eta,+}}-\mathbf1_{E_{\eta,-}},
$$
and hence
$$
 T_{m_{\eta,F}}=S_{E_{\eta,+}}-S_{E_{\eta,-}}.
$$
By the definition of $P_q(\cI)$, we obtain
$$
 \|T_{m_{\eta,F}}\|_{L^q\to L^q}
 \le 2P_q(\cI),
$$
uniformly in $F$ and $\eta$. Let now $(\varepsilon_I)_{I\in F}$ be a family of independent Rademacher variables on a probability
space $(\Omega,\mathbb P)$ and put
$\varepsilon(\omega):=(\varepsilon_I(\omega))_{I\in F}$.
Applying the above estimate with
$\eta=\varepsilon(\omega)$ and using the identity
$$
 T_{m_{\varepsilon(\omega),F}}f
 =\sum_{I\in F}\varepsilon_I(\omega)S_I f,
$$
we obtain, by the Khintchine inequality and Fubini's
theorem,
\begin{align*}
 \left\|\left(\sum_{I\in F}|S_I f|^2\right)^{1/2}
 \right\|_q
 &\lesssim_q
 \left(\int_\Omega
 \left\|\sum_{I\in F}\varepsilon_I(\omega)S_I f
 \right\|_q^q\,d\mathbb P(\omega)\right)^{1/q}\\
 &\le 2P_q(\cI)\|f\|_q.
\end{align*}
Exhausting $\cI$ by finite subfamilies and applying
the monotone convergence theorem gives \textup{(i)}.

\smallskip

We now use Lemma~\ref{step} to prove the remaining
implication \textup{(i)}$\Rightarrow$\textup{(iii)}
and establish the quantitative assertion of the theorem.
Suppose that
$$
 \|S^{\cI}f\|_q\le \mathsf{A}_q\|f\|_q
 \qquad(f\in L^q(\R)).
$$
By homogeneity, it suffices to consider symbols
$m\in V_2(\cI)$ admitting a representative, still
denoted by $m$, such that
$$
 |m|\le1,\qquad v_2(m;I)\le1
 \quad(I\in\cI).
$$
Indeed, projection onto the closed unit disk does
not increase variation, and the general estimate
will follow by scaling and taking the infimum
over admissible representatives.

For each $I\in\cI$, define a function
$w_I:I^\circ\to[0,1]$ by
$$
 w_I(x):=
 \sup_{\substack{t_0<\cdots<t_n=x\\t_j\in I^\circ}}
 \sum_{j=1}^n|m(t_j)-m(t_{j-1})|^2,
$$
where chains consisting of a single point are
allowed, with the corresponding sum equal to zero.
By appending $y$ to any chain ending at $x$ and
taking the supremum over such chains, we obtain
\begin{equation}\label{eq:variation-control}
 |m(y)-m(x)|^2
 \le w_I(y)-w_I(x)
 \qquad(x<y,\ x,y\in I^\circ).
\end{equation}
In particular, $w_I$ is nondecreasing.

For each integer $k\ge0$, let $\cJ_{I,k}$ be the
partition of $I^\circ$ into the nonempty level sets
of $\lfloor4^kw_I\rfloor$.
By monotonicity of $w_I$, these level sets are
intervals, possibly degenerate. Since $0\le w_I\le1$,
we have
$$
 \#\cJ_{I,k}\le4^k+1.
$$
Moreover, $\cJ_{I,k}$ is a refinement of
$\cJ_{I,k-1}$ for every $k\ge1$.

For each $J\in\cJ_{I,k}$, choose a point $x_J\in J$
and define
$$
 m_k(\xi):=m(x_J)
 \qquad(\xi\in J).
$$
This defines $m_k$ on the union of the interiors
of the intervals of $\cI$; its values on the
remaining null set may be chosen arbitrarily.
Since, for any two points $x,y\in J$,
$$
 |w_I(y)-w_I(x)|\le4^{-k},
$$
it follows from \eqref{eq:variation-control} that
$$
 |m(x)-m(y)|\le2^{-k}.
$$
Consequently,
$$
 \|m_k\|_\infty\le1,\qquad
 \|m-m_k\|_\infty\le2^{-k}
 \qquad(k\ge0).
$$
In particular, for every $k\ge1$,
$$
 \|m_k-m_{k-1}\|_\infty\le3\cdot2^{-k}.
$$
Since $\cJ_{I,k}$ is a refinement of $\cJ_{I,k-1}$,
the difference $m_k-m_{k-1}$ is constant on each
interval of $\cJ_{I,k}$.

Disregarding degenerate intervals, which do not
affect the corresponding Fourier multipliers,
we may apply \eqref{eq:step-multiplier} with
$N=4^k+1$ to obtain
\begin{align*}
 \|m_k-m_{k-1}\|_{\mathcal M_q(\R)}
 &\le C_q\mathsf{A}_q(4^k+1)^{\alpha_q}
       \|m_k-m_{k-1}\|_\infty\\
 &\le 3C_q\mathsf{A}_q(4^k+1)^{\alpha_q}2^{-k}\\
 &\lesssim_q \mathsf{A}_q\,2^{-k(1-2\alpha_q)}
 \qquad(k\ge1).
\end{align*}
Applying the same estimate to $m_0$ with $N=2$,
we also obtain
$$
 \|m_0\|_{\mathcal M_q(\R)}\lesssim_q \mathsf{A}_q.
$$
Since $\alpha_q<1/2$, we have
$$
 \|m_0\|_{\mathcal M_q(\R)}
 +\sum_{k=1}^\infty
 \|m_k-m_{k-1}\|_{\mathcal M_q(\R)}
 \le C_q\mathsf{A}_q.
$$
Thus the telescoping series
$$
 T_{m_0}+\sum_{k=1}^\infty T_{m_k-m_{k-1}}
$$
converges in the operator norm on $L^q(\R)$
to a bounded linear operator $T$ satisfying
$$
 \|T\|_{L^q\to L^q}\le C_q\mathsf{A}_q.
$$
On the other hand, since $m_k\to m$ in $L^\infty(\R)$,
Plancherel's identity gives
$$
 \|T_{m_k}f-T_m f\|_2
 \le\|m_k-m\|_\infty\|f\|_2\to0
$$
for every Schwartz function $f$.
As the partial sums of the above series are precisely
the operators $T_{m_k}$, we also have
$T_{m_k}f\to Tf$ in $L^q(\R)$.
By uniqueness of the limit in the sense of
distributions, $Tf=T_m f$ for every Schwartz
function $f$.
Hence $m\in\mathcal M_q(\R)$ and
$$
 \|m\|_{\mathcal M_q(\R)}\le C_q\mathsf{A}_q.
$$

Rescaling and taking the infimum over admissible
representatives of $m$, we obtain
$$
 \|m\|_{\mathcal M_q(\R)}
 \le C_q\mathsf{A}_q\|m\|_{V_2(\cI)}
 \qquad(m\in V_2(\cI)).
$$
This proves \textup{(i)}$\Rightarrow$\textup{(iii)}
and completes the proof of the equivalence of the
five conditions.

To extend the above multiplier estimate to the
range $q\le p\le q'$, we use duality and interpolation.
Since $T_m^*=T_{\overline m}$ and
$\|\overline m\|_{V_2(\cI)}=\|m\|_{V_2(\cI)}$,
duality gives
$$
 \|m\|_{\mathcal M_{q'}(\R)}
 \le C_q\mathsf{A}_q\|m\|_{V_2(\cI)}.
$$
By interpolation between the estimates at $q$
and $q'$, we obtain
$$
 \sup_{q\le p\le q'}\|m\|_{\mathcal M_p(\R)}
 \le C_q\mathsf{A}_q\|m\|_{V_2(\cI)}.
$$
The corresponding assertion for $V_1(\cI)$ follows
from the inequality
$\|m\|_{V_2(\cI)}\le\|m\|_{V_1(\cI)}$.
\end{proof}

\subsection*{A direct proof of \textup{(i)}\texorpdfstring{$\Rightarrow$}{ implies }\textup{(iv)}} 
In the proof of Theorem~\ref{abs2}, the multiplier
estimate for $V_1(\cI)$ was obtained as an immediate
consequence of the corresponding estimate for
$V_2(\cI)$. We now give a direct argument for ordinary
variation, based on the Stieltjes representation of
functions of bounded variation. This argument yields
the explicit estimate
\begin{equation}\label{eq:ordinary-variation-bound}
 \sup_{q\le p\le q'}\|m\|_{\mathcal M_p(\R)}
 \le \mathsf{A}_qR_{q'}\|m\|_{V_1(\cI)}
 \qquad(m\in V_1(\cI)),
\end{equation}
where $\mathsf{A}_q$ is the constant in the upper square
function estimate for $\cI$ on $L^q(\R)$ and $R_{q'}$
is the constant in Rubio de Francia's inequality
at $q'$.

Let $m\in V_1(\cI)$ and choose a representative of
$m$, still denoted by $m$, having uniformly bounded
variation on the intervals of $\cI$. Without
increasing its variation, we may assume that this
representative is bounded by $\|m\|_\infty$ and is
right-continuous on the interior of each interval.

For Schwartz functions $f,g$ and each $I\in\cI$,
writing $I^\circ=(a_I,b_I)$, define
$$
 H_I(t):=\langle S_{I\cap(t,\infty)}f,g\rangle,
 \qquad a_I\le t\le b_I,
$$
where the values at infinite endpoints are defined
by taking limits. By Plancherel's identity,
$$
 H_I(t)=\int_{I\cap(t,\infty)}
 \widehat f(\xi)\overline{\widehat g(\xi)}\,d\xi.
$$
The Stieltjes representation of $m$ on $I^\circ$
and Fubini's theorem give
$$
 \int_I m\widehat f\,\overline{\widehat g}
 =m(a_I+)H_I(a_I)+\int_{I^\circ}H_I(t)\,dm(t),
$$
where $m(a_I+)$ denotes the right-hand limit of $m$
at $a_I$, with the usual interpretation if
$a_I=-\infty$, and $dm$ is the finite complex
Stieltjes measure associated with $m$ on $I^\circ$.
Since the total variation of $dm$ does not exceed
$v_1(m;I)$, we obtain
$$
 \left|\int_I m\widehat f\,\overline{\widehat g}\right|
 \le \bigl(|m(a_I+)|+v_1(m;I)\bigr)
 \sup_{a_I\le t\le b_I}|H_I(t)|.
$$

Let $F$ be a finite subfamily of $\cI$.
Since $\widehat f\,\overline{\widehat g}\in L^1(\R)$,
the function $H_I$ is continuous on the extended
closed interval $[a_I,b_I]$. Thus, for each $I\in F$,
we may choose a point $t_I\in[a_I,b_I]$ such that
$$
 |H_I(t_I)|=\sup_{a_I\le t\le b_I}|H_I(t)|.
$$
Set $J_I:=I\cap(t_I,\infty)$, with the conventions
$J_I=I$ if $t_I=-\infty$ and $J_I=\emptyset$ if
$t_I=\infty$.
Since $J_I\subseteq I$, Plancherel's identity gives
$$
 H_I(t_I)=\langle S_I f,S_{J_I}g\rangle.
$$
Hence, by the Cauchy--Schwarz and H\"older inequalities,
\begin{align*}
 \sum_{I\in F}\sup_{a_I\le t\le b_I}|H_I(t)|
 &=\sum_{I\in F}|\langle S_I f,S_{J_I}g\rangle|\\
 &\le \|S^{\cI}f\|_q
 \left\|\left(\sum_{I\in F}|S_{J_I}g|^2\right)^{1/2}
 \right\|_{q'}\\
 &\le \mathsf{A}_qR_{q'}\|f\|_q\|g\|_{q'}.
\end{align*}
In the last step, we have used the assumed upper
square function estimate for $\cI$ on $L^q(\R)$
and Rubio de Francia's inequality
\cite[Theorem~1.2]{Rubio} for the family of nondegenerate
intervals $J_I$, $I\in F$, which have pairwise
disjoint interiors.

Combining the above estimates, we obtain
$$
 \left|\sum_{I\in F}
 \int_I m\widehat f\,\overline{\widehat g}\right|
 \le \mathsf{A}_qR_{q'}
 \left(\|m\|_\infty+\sup_{I\in\cI}v_1(m;I)\right)
 \|f\|_q\|g\|_{q'}.
$$
Exhausting $\cI$ by finite subfamilies, applying
the dominated convergence theorem and taking
the infimum over admissible representatives of $m$,
we conclude that
$$
 |\langle T_m f,g\rangle|
 \le \mathsf{A}_qR_{q'}\|m\|_{V_1(\cI)}
 \|f\|_q\|g\|_{q'}.
$$
By duality and density, this yields
$$
 \|m\|_{\mathcal M_q(\R)}
 \le \mathsf{A}_qR_{q'}\|m\|_{V_1(\cI)}.
$$
Since complex conjugation preserves the
$V_1(\cI)$ norm, duality gives the same estimate
at $q'$, and interpolation yields
\eqref{eq:ordinary-variation-bound}.

\subsection{Transfer of weighted dyadic multiplier estimates}

The following lemma shows that the multiplier inclusions
for the classical dyadic partition $\mathcal D$ extend
to an arbitrary partition into bounded intervals,
provided that upper square function estimates hold
in the two dual weighted spaces.

\begin{lemma}\label{weightedtransfer}
Let $\cJ$ be a partition of $\R$ into bounded
intervals. Fix $1<p<\infty$ and $w\in A_p(\R)$,
and put $\sigma=w^{1-p'}$. Suppose that
$$
 \|S^{\cJ}f\|_{p,w}\le A\|f\|_{p,w},
 \qquad
 \|S^{\cJ}g\|_{p',\sigma}
 \le B\|g\|_{p',\sigma}
$$
for all $f\in L^p(\R,w\,dx)$ and $g\in L^{p'}(\R,\sigma\,dx)$.
Let $1\le s<\infty$ and suppose that the inclusion
$$
 V_s(\mathcal D)\hookrightarrow\mathcal M_p(\R,w)
$$
holds with norm at most $K$. Then
$$
 V_s(\cJ)\hookrightarrow\mathcal M_p(\R,w),
$$
and, more precisely,
$$
 \|m\|_{\mathcal M_p(\R,w)}
 \le 3c_pABK\|m\|_{V_s(\cJ)}
 \qquad(m\in V_s(\cJ)),
$$
where $c_p$ depends only on $p$.

If the lengths of the intervals of $\cJ$
are integer powers of two and each length occurs
at most twice, the factor $3$ may be replaced by $1$.
\end{lemma}

\begin{proof}
Let $m\in V_s(\cJ)$ and let $F$ be a finite
subfamily of $\cJ$.
For each $I\in F$, choose a distinct dyadic interval
$D_I\in\mathcal D$ and a translation parameter
$\tau_I$ such that
$$
 I+\tau_I\subseteq D_I
$$
up to endpoints. This is possible since the
positive dyadic intervals have arbitrarily large
lengths. If the lengths of the intervals of $\cJ$
are integer powers of two and each length occurs
at most twice, we may assign the intervals of
length $2^j$ to distinct members of
$\{\pm[2^j,2^{j+1})\}$. In this case, $I+\tau_I$
coincides with $D_I$ up to endpoints. We define an auxiliary symbol $b$ by
$$
 b(\xi)=
 \begin{cases}
 m(\xi-\tau_I),&\xi\in I+\tau_I,\ I\in F,\\
 0,&\text{otherwise},
 \end{cases}
$$
where the values at the endpoints may be chosen
arbitrarily. Then $b\in V_s(\mathcal D)$ and
$$
 \|b\|_{V_s(\mathcal D)}
 \le 3\|m\|_{V_s(\cJ)}.
$$
Indeed, extending the translated symbol by zero on $D_I$
introduces at most two additional jumps. Thus,
by Minkowski's inequality,
$$
 v_s(b;D_I)\le v_s(m;I)+2\|m\|_\infty,
$$
for suitable choices of the representative of $m$.
Taking the infimum over admissible representatives
gives the asserted norm estimate.
If each translated interval $I+\tau_I$ coincides
with $D_I$ up to endpoints, the factor $3$ may be
replaced by $1$.

For $f,g\in C_c^\infty(\R)$, we set
$$
 h_I=\mathrm{Mod}_{\tau_I}S_I f,\qquad
 k_I=\mathrm{Mod}_{\tau_I}S_I g,
 \qquad I\in F,
$$
where $\mathrm{Mod}_\tau h(x)=e^{2\pi i\tau x}h(x)$.
The Fourier transforms of $h_I$ and $k_I$ are
supported, up to null sets, in $I+\tau_I$.

By the disjointness of the translated intervals
and Plancherel's identity,
$$
 \langle T_bh_I,k_J\rangle=0
 \qquad(I,J\in F,\ I\ne J).
$$
Moreover, by the definition of $b$ and a change
of variables,
$$
 \langle T_bh_I,k_I\rangle
 =\int_I m\,\widehat f\,\overline{\widehat g}.
$$
Consequently, for every choice of signs
$\eta_I\in\{-1,1\}$, $I\in F$,
$$
 \sum_{I\in F}\int_I m\,\widehat f\,\overline{\widehat g}
 =
 \left\langle
 T_b\sum_{I\in F}\eta_I h_I,\
     \sum_{I\in F}\eta_I k_I
 \right\rangle.
$$
Taking $\eta_I=\varepsilon_I$, where the $\varepsilon_I$ are
independent Rademacher variables, and averaging, we obtain
\begin{equation}\label{translatedpair}
 \sum_{I\in F}\int_I m\,\widehat f\,\overline{\widehat g}
 =
 \mathbb E_\varepsilon\left\langle
 T_b\sum_{I\in F}\varepsilon_I h_I,\
     \sum_{I\in F}\varepsilon_I k_I
 \right\rangle.
\end{equation}

The two sums in the pairing belong to $L^2(\R)$
and to the respective weighted spaces
$L^p(\R,w\,dx)$ and $L^{p'}(\R,\sigma\,dx)$.
By the assumed inclusion
$V_s(\mathcal D)\hookrightarrow\mathcal M_p(\R,w)$,
we have
$$
 \|T_b\|_{L^p(w)\to L^p(w)}
 \le K\|b\|_{V_s(\mathcal D)}.
$$
The bounded extension of $T_b$ to $L^p(\R,w\,dx)$
agrees with its $L^2$ realization on
$L^2(\R)\cap L^p(\R,w\,dx)$.
This follows by simultaneous approximation by
functions in $C_c^\infty(\R)$.

Applying the above multiplier estimate and
H\"older's inequality, first on $\R$ and then
in the probability space, we obtain
\begin{align*}
 &\left|\sum_{I\in F}
       \int_I m\,\widehat f\,\overline{\widehat g}\right|\\
 &\qquad\le K\|b\|_{V_s(\mathcal D)}
 \left(\mathbb E_\varepsilon
       \left\|\sum_{I\in F}\varepsilon_Ih_I
       \right\|_{p,w}^p\right)^{1/p}
 \left(\mathbb E_\varepsilon
       \left\|\sum_{I\in F}\varepsilon_Ik_I
       \right\|_{p',\sigma}^{p'}\right)^{1/p'}.
\end{align*}
By the upper Khintchine inequality and the
assumed square function estimate,
\begin{align*}
 \left(\mathbb E_\varepsilon
       \left\|\sum_{I\in F}\varepsilon_Ih_I
       \right\|_{p,w}^p\right)^{1/p}
 &\le k_p
 \left\|\left(\sum_{I\in F}|S_I f|^2\right)^{1/2}
 \right\|_{p,w}\\
 &\le k_pA\|f\|_{p,w},
\end{align*}
where $k_p$ denotes an upper Khintchine constant
and we have used the identity
$|\mathrm{Mod}_{\tau_I}S_I f|=|S_I f|$.
Similarly,
$$
 \left(\mathbb E_\varepsilon
       \left\|\sum_{I\in F}\varepsilon_Ik_I
       \right\|_{p',\sigma}^{p'}\right)^{1/p'}
 \le k_{p'}B\|g\|_{p',\sigma}.
$$
Combining these estimates with the bound for
$\|b\|_{V_s(\mathcal D)}$, we conclude that
$$
 \left|\sum_{I\in F}
       \int_I m\,\widehat f\,\overline{\widehat g}\right|
 \le 3c_pABK\|m\|_{V_s(\cJ)}
       \|f\|_{p,w}\|g\|_{p',\sigma},
$$
where $c_p=k_pk_{p'}$.

Finally, exhausting $\cJ$ by finite
subfamilies and applying the dominated convergence
theorem, we obtain
$$
 |\langle T_m f,g\rangle|
 \le 3c_pABK\|m\|_{V_s(\cJ)}
       \|f\|_{p,w}\|g\|_{p',\sigma}.
$$
By duality and density,
$$
 \|m\|_{\mathcal M_p(\R,w)}
 \le 3c_pABK\|m\|_{V_s(\cJ)}.
$$
The improved estimate in the special case follows
from the corresponding bound for
$\|b\|_{V_s(\mathcal D)}$.
\end{proof}

\section{Moments of the endpoint set}\label{sec:moments}
As outlined in Section~\ref{sec:statements}, the proof
of Theorem~\ref{dyadicweighted} relies on uniform
moment estimates for the discretized endpoint sets
of the partitions satisfying \eqref{eq:lengths}. Throughout
this section, we use the constants $\Lambda_t(K)$ defined in
\eqref{constant:Lambda}. Our aim is to prove the bound for $D_t(E)$ in
\eqref{constant:D}.

We begin with an arithmetic criterion that allows us to obtain
the required moment estimates uniformly over a collection of
subsets of $\Z$. Let $G$ be a discrete abelian group. For each finite subset
$A\subseteq G$ and each $v\in G$, let
$$
 R(v,A):=\#\left\{
 (\varepsilon_a)_{a\in A}\in\{-1,0,1\}^A:
 \sum_{a\in A}\varepsilon_a a=v
 \right\}.
$$
We shall use Pisier's arithmetic characterization of Sidon sets
\cite[Theorem~1, (iii)$\Rightarrow$(i)]{Pisier}.
According to this result, a set $S\subseteq G$ with $0\notin S$
is a Sidon set if there exists $\theta<1$ such that
$$
 \sup_{v\in G} R(v,A)\le 3^{\theta\#A}
$$
for every finite subset $A\subseteq S$. In particular, there
exists a constant $C_S$ such that every trigonometric polynomial
$P$ on the compact dual group $\widehat G$ with spectrum contained
in $S$ satisfies
$$
 \sum_{a\in S} |\widehat P(a)|
 \le C_S \|P\|_{L^\infty(\widehat G)}.
$$
The statement of Pisier's theorem \cite[Theorem~1]{Pisier} leaves the dependence of $C_S$
on $\theta$ implicit, so in the proof of the following lemma we
include a short direct-sum argument showing that $C_S$ can be
bounded in terms of $\theta$ alone.

\begin{lemma}\label{count-mom}
Let $\mathcal K$ be a collection of subsets of $\Z$.
Suppose that, for every $K\in\mathcal K$ and every
finite subset $A$ of $K\setminus\{0\}$ of cardinality
$m\ge1$,
$$
 3^{-m}\sup_{v\in\Z} R(v,A)\le h(m),
$$
where $h:\{1,2,\ldots\}\to[0,\infty)$ is independent of $K$ and satisfies
$$
 \limsup_{m\to\infty}h(m)^{1/m}<1.
$$
Then there exists a constant $C_h$, depending only
on $h$, such that
$$
 \Lambda_t(K)\le C_h\sqrt{t}
 \qquad(K\in\mathcal K,\ 2\le t<\infty).
$$
\end{lemma}

\begin{proof}
By the assumption on $h$, there exists $\theta<1$
such that
$$
 \sup_{v\in\Z} R(v,A)\le 3^{\theta m}
$$
for all sufficiently large $m$, uniformly over
$K\in\mathcal K$ and all finite subsets
$A\subseteq K\setminus\{0\}$ of cardinality $m$.
On the other hand, for every such set $A$,
$$
 R(v,A)\le 3^{m-1}.
$$
Indeed, once the coefficients corresponding to
$m-1$ elements of $A$ have been fixed, the coefficient
of the remaining nonzero integer has at most one
possible value. Increasing $\theta$, if necessary,
we obtain
$$
 \sup_{v\in\Z} R(v,A)\le 3^{\theta\#A}
$$
for every finite subset $A$ of $K\setminus\{0\}$,
uniformly over $K\in\mathcal K$.

We claim that the Sidon constants of the sets $K\setminus\{0\}$,
$K\in\mathcal K$, are bounded by a constant $D$ depending only on
$\theta$. Let $\mathcal A_\theta$ consist of all nonempty finite sets
$A\subseteq\Z\setminus\{0\}$ such that
$\sup_{n\in\Z}R(n,B)\le 3^{\theta\#B}$ for every $B\subseteq A$.
In the discrete group $G_\theta=\bigoplus_{A\in\mathcal A_\theta}\Z$,
put $S_\theta=\bigcup_{A\in\mathcal A_\theta}\iota_A(A)$, where $\iota_A$
denotes the embedding into the coordinate indexed by $A$.
Given a finite $B\subseteq S_\theta$, write $B_A=\iota_A^{-1}(B)$.
Since the coefficients in distinct coordinates can be chosen independently,
$$
 \sup_{v\in G_\theta}R(v,B)
 =\prod_{A:\,B_A\ne\varnothing}\sup_{n\in\Z}R(n,B_A)
 \le 3^{\theta\sum_A\#B_A}
 =3^{\theta\#B}.
$$
Thus $S_\theta$ is a Sidon set by
\cite[Theorem~1, (iii)$\Rightarrow$(i)]{Pisier}.

Let $D$ be its Sidon constant. For every $A\in\mathcal A_\theta$, a
trigonometric polynomial $P$ on $\mathbb T$ with spectrum in $A$ lifts
to the polynomial $x\mapsto P(x_A)$ on
$\widehat G_\theta=\prod_{A\in\mathcal A_\theta}\mathbb T$ with the
same coefficients and the same supremum norm. Hence the Sidon inequality
holds with constant $D$ on every $A\in\mathcal A_\theta$. Every nonempty
finite subset of each $K\setminus\{0\}$ belongs to $\mathcal A_\theta$,
and $S_\theta$ depends only on $\theta$. This proves the claim.

We now pass from the Sidon estimate to the moment
estimate. Fix $K\in\mathcal K$ and a finite subset
$A$ of $K\setminus\{0\}$. 
Let $\mathcal P_A$ be the subspace of $C(\mathbb T)$ spanned by
the characters $x\mapsto e(kx)$, $k\in A$. For each choice of
signs $\sigma=(\sigma_k)_{k\in A}\in\{-1,1\}^A$, define a linear
functional $\ell_\sigma$ on $\mathcal P_A$ by
$$
 \ell_\sigma(P):=\sum_{k\in A}b_k\sigma_k,
 \qquad P(x)=\sum_{k\in A}b_ke(kx).
$$
Since $A$ has Sidon constant at most $D$, we have
$$
 |\ell_\sigma(P)|
 \le \sum_{k\in A}|b_k|
 \le D\|P\|_{C(\mathbb T)}.
$$
By the Hahn--Banach theorem, $\ell_\sigma$ extends to a bounded
linear functional on $C(\mathbb T)$ with the same norm.
The Riesz representation theorem gives a complex Borel measure
$\nu_\sigma$ on $\mathbb T$ with total variation at most $D$
such that
$$
 \ell_\sigma(P)=\int_{\mathbb T}P(x)\,d\nu_\sigma(x)
 \qquad(P\in\mathcal P_A).
$$
In particular, taking $P(x)=e(kx)$ gives
$\int_{\mathbb T}e(kx)\,d\nu_\sigma(x)=\sigma_k$ for every $k\in A$.

Let $\mu_\sigma$ be the image of $\nu_\sigma$ under the reflection
$x\mapsto -x$ on $\mathbb T$. Then $\|\mu_\sigma\|=\|\nu_\sigma\|\le D$
and, with our Fourier transform convention,
$$
 \widehat\mu_\sigma(k)
 =\int_{\mathbb T}e(-kx)\,d\mu_\sigma(x)
 =\int_{\mathbb T}e(kx)\,d\nu_\sigma(x)
 =\sigma_k
 \qquad(k\in A).
$$

Fix $2\le t<\infty$ and let $P\in\mathcal P_A$, say
$$
 P(x)=\sum_{k\in A}c_ke(kx).
$$
For each choice of signs $\sigma$, put
$$
 P_\sigma(x)=\sum_{k\in A}\sigma_kc_ke(kx).
$$
Since $\widehat\mu_\sigma(k)=\sigma_k$ for every $k\in A$, we have
$$
 (\mu_\sigma*P_\sigma)(x)
 =\sum_{k\in A}\widehat\mu_\sigma(k)\sigma_kc_ke(kx)
 =P(x).
$$
Young's inequality and the bound $\|\mu_\sigma\|\le D$ therefore give
$$
 \|P\|_t\le D\|P_\sigma\|_t
$$
for every choice of signs. Now let $(\sigma_k)_{k\in A}$ be independent Rademacher signs. Averaging over the signs, we obtain
$$
 \|P\|_t^t
 \le D^t\int_{\mathbb T}
       \mathbb E_\sigma\left|
       \sum_{k\in A}\sigma_kc_ke(kx)\right|^t\,dx.
$$
For each $x\in\mathbb T$, Khintchine's inequality gives
$$
 \left(\mathbb E_\sigma\left|
       \sum_{k\in A}\sigma_kc_ke(kx)\right|^t\right)^{1/t}
 \le C\sqrt{t}\left(\sum_{k\in A}|c_k|^2\right)^{1/2},
$$
where $C$ is an absolute constant. It follows that
$$
 \|P\|_t\le CD\sqrt{t}
       \left(\sum_{k\in A}|c_k|^2\right)^{1/2}.
$$

If $0\in K$, we include the constant coefficient $c_0$ by writing
$$
 \|c_0+P\|_t
 \le |c_0|+CD\sqrt{t}\left(\sum_{k\in A}|c_k|^2\right)^{1/2}
 \le (1+C^2D^2t)^{1/2}
       \left(|c_0|^2+\sum_{k\in A}|c_k|^2\right)^{1/2}.
$$
Since $A$ was an arbitrary finite subset of $K\setminus\{0\}$ and
$D$ depends only on $h$, we conclude that
$\Lambda_t(K)\le C_h\sqrt{t}$ uniformly over $K\in\mathcal K$.
\end{proof}

We shall use the following estimate for the
representation counts $R(v,A)$.

\begin{lemma}\label{digitcount}
Let $A\subset\Z$ be a finite set of cardinality $m$.
Suppose that there exist $2k$ distinct elements
$a_1,b_1,\ldots,a_k,b_k$ of $A$ with $a_i<b_i$
for $1\le i\le k$, such that the $2^k$ sums
$$
 \sum_{i\in H}(b_i-a_i),
 \qquad H\subseteq\{1,\ldots,k\},
$$
are pairwise distinct, with the empty sum understood
to be zero. Then
$$
 \sup_{v\in\Z}R(v,A)\le 3^{m-2k}8^k.
$$
\end{lemma}

\begin{proof}
Fix $v\in\Z$. We recall that $R(v,A)$ is the number
of choices of coefficients
$(\varepsilon_a)_{a\in A}\in\{-1,0,1\}^A$
satisfying
$$
 \sum_{a\in A}\varepsilon_a a=v.
$$
We divide the set $\{-1,0,1\}^A$ into
$3^{m-2k}8^k$ classes and show that each class
contains at most one such choice of coefficients. Set
$$
 A_0:=A\setminus\{a_1,b_1,\ldots,a_k,b_k\},
 \qquad d_i:=b_i-a_i,\quad 1\le i\le k.
$$
Since the elements $a_1,b_1,\ldots,a_k,b_k$ are
distinct, we have $\#A_0=m-2k$. Every choice of
coefficients $(\varepsilon_a)_{a\in A}$ is uniquely
determined by the coefficients
$(\varepsilon_a)_{a\in A_0}$ and the $k$ pairs
of coefficients
$(\varepsilon_{a_i},\varepsilon_{b_i})$,
$1\le i\le k$. We decompose the set $\{-1,0,1\}^2$ of the nine
possible pairs of coefficients into eight classes:
the two-element class
$$
 \{(1,0),(0,1)\}
$$
and the seven singleton classes consisting of
the remaining pairs.

We say that two choices of coefficients in
$\{-1,0,1\}^A$ belong to the same class if they
coincide on $A_0$ and, for each $1\le i\le k$,
their corresponding pairs of coefficients belong
to the same class of the above partition of
$\{-1,0,1\}^2$.
Since there are $3^{m-2k}$ possible choices of
coefficients on $A_0$ and eight possible classes
for each pair of coefficients, we obtain a
partition of $\{-1,0,1\}^A$ into exactly
$3^{m-2k}8^k$ classes.

We fix one of these classes and let
$K\subseteq\{1,\ldots,k\}$ consist of those indices
$i$ for which the corresponding class of pairs
of coefficients is $\{(1,0),(0,1)\}$.
Thus, within the fixed class, the coefficients
on $A_0$ and the pairs of coefficients corresponding
to $i\notin K$ are uniquely determined, whereas
for each $i\in K$ there are two possible choices,
namely $(1,0)$ and $(0,1)$.

We denote by $(\varepsilon_a^0)_{a\in A}$ the
choice of coefficients in the fixed class for which
$$
 (\varepsilon_{a_i}^0,\varepsilon_{b_i}^0)=(1,0)
 \qquad(i\in K),
$$
and set
$$
 v_0:=\sum_{a\in A}\varepsilon_a^0 a.
$$
Every choice of coefficients in the fixed class
is obtained from $(\varepsilon_a^0)_{a\in A}$
by replacing $(1,0)$ by $(0,1)$ precisely for
those indices $i$ belonging to some subset
$H\subseteq K$.
For each such index $i$, this replacement changes
the contribution of the pair $\{a_i,b_i\}$ to
the sum from $a_i$ to $b_i$, and hence increases
the sum by $d_i$. Consequently, the value of the sum corresponding to the subset $H$ is
$$
 v_0+\sum_{i\in H}d_i.
$$
By hypothesis, these values are pairwise distinct
as $H$ ranges over the subsets of $K$.
It follows that distinct choices of coefficients
within the fixed class yield distinct values
of the sum $\sum_{a\in A}\varepsilon_a a$.
In particular, at most one choice of coefficients
in this class satisfies
$$
 \sum_{a\in A}\varepsilon_a a=v.
$$

Since the total number of classes is
$3^{m-2k}8^k$, we conclude that
$$
 R(v,A)\le 3^{m-2k}8^k.
$$
Taking the supremum over $v\in\Z$ completes
the proof.
\end{proof}

We now establish the moment estimate for partitions
satisfying \eqref{eq:lengths}. The proof relies on
the geometric observation that the distance between
any two distinct points of the endpoint set is
comparable to the largest length of the intervals
lying between them.

Using this observation, we show that from any
sufficiently large finite subset of a discretized
endpoint set one can select $2k$ distinct points
$a_1,b_1,\ldots,a_k,b_k$, with $a_i<b_i$, where
$k$ is at least a fixed proportion of the cardinality
of the subset, and the differences $b_i-a_i$,
when arranged in increasing order, grow by a factor
of at least three. This ensures that all subset sums
of these differences are pairwise distinct, allowing
us to apply Lemma~\ref{digitcount}.

\begin{theorem}\label{thm:lacunary-line}
Let $\cI$ be a partition of $\R$ into bounded
intervals satisfying \eqref{eq:lengths}, and let
$$
 E=\R\setminus\bigcup_{I\in\cI}I^\circ.
$$
Then
\begin{equation}\label{eq:lacunary-moments}
 D_t(E)=\sup_{n\in\Z}\Lambda_t(\lfloor2^nE\rfloor)
 \le C_{B(\cI)}\sqrt{t}
 \qquad(2\le t<\infty),
\end{equation}
where $C_{B(\cI)}$ depends only on $B(\cI)$.
\end{theorem}

\begin{proof}
Fix $n\in\Z$ and consider the dilation
$\delta_n:\R\to\R$ given by $\delta_n(x)=2^nx$.
The partition
$$
 \cI^{(n)}:=\{\delta_n(I):I\in\cI\}
$$
has endpoint set $2^nE$ and satisfies $B(\cI^{(n)})=B(\cI)$,
since dilation by $2^n$ sends $[h,2h)$ to $[2^nh,2^{n+1}h)$.
We establish the required moment estimate for
$\lfloor2^nE\rfloor$ with a constant independent
of $n$.

We first establish a geometric property of the
endpoint set $2^nE$. Given $x,y\in2^nE$ with $x<y$,
we set
$$
 \cI^{(n)}(x,y):=
 \{I\in\cI^{(n)}:I^\circ\subseteq(x,y)\}.
$$
Since neither $x$ nor $y$ belongs to the interior
of any interval of $\cI^{(n)}$, every interval of
$\cI^{(n)}$ whose interior intersects $(x,y)$
belongs to $\cI^{(n)}(x,y)$. Moreover, since $2^nE$
has measure zero, we have
$$
 y-x=\sum_{I\in\cI^{(n)}(x,y)}|I|.
$$
In particular, the family of lengths
$(|I|)_{I\in\cI^{(n)}(x,y)}$ is summable and
therefore attains its maximum. We denote this
maximum by
$$
 L(x,y):=\max_{I\in\cI^{(n)}(x,y)}|I|.
$$

Write $L=L(x,y)$. For every $j\ge0$, at most $B(\cI)$ of the
intervening intervals have length in $(2^{-j-1}L,2^{-j}L]$.
Indeed, any finite collection in $(h,2h]$ lies in $[h',2h')$
for some $h'>h$ sufficiently close to $h$. Summing their lengths gives
\begin{equation}\label{eq:lacunary-span}
 L(x,y)\le y-x\le B(\cI) L(x,y)\sum_{j\ge0}2^{-j}=2B(\cI) L(x,y).
\end{equation}

We now use \eqref{eq:lacunary-span} to select
pairs of elements of a finite subset of
$\lfloor2^nE\rfloor$ satisfying the assumptions
of Lemma~\ref{digitcount}.

Let
$$
 A=\{a_1,\ldots,a_m\}
 \subseteq\lfloor2^nE\rfloor\setminus\{0\},
 \qquad a_1<\cdots<a_m,
$$
where $m\ge3$. For each $1\le i\le m$, we choose
$x_i\in2^nE$ such that $\lfloor x_i\rfloor=a_i$.
Since the integers $a_i$ are strictly increasing,
we have $x_1<\cdots<x_m$.

Set $r:=\lfloor m/3\rfloor$ and group the first
$3r$ elements of $A$ into the triples
$$
 (a_{3j-2},a_{3j-1},a_{3j}),
 \qquad 1\le j\le r.
$$
For each $1\le j\le r$, we set
$$
 d_j:=a_{3j}-a_{3j-2},\qquad
 s_j:=x_{3j}-x_{3j-2},\qquad
 L_j:=L(x_{3j-2},x_{3j}).
$$
Since $a_{3j-2}<a_{3j-1}<a_{3j}$ are integers,
we have $d_j\ge2$. On the other hand, the identities
$\lfloor x_i\rfloor=a_i$ imply that
$$
 |d_j-s_j|<1.
$$
Consequently,
$$
 \frac12d_j\le d_j-1<s_j
 <d_j+1\le\frac32d_j.
$$
Combining these inequalities with
\eqref{eq:lacunary-span}, we obtain
\begin{equation}\label{eq:lacunary-rounding}
 \frac23L_j<d_j<4B(\cI)L_j.
\end{equation}

Since $x_1<\cdots<x_m$, the intervals
$(x_{3j-2},x_{3j})$, $1\le j\le r$, are pairwise
disjoint. Consequently, the families
$$
 \cI^{(n)}(x_{3j-2},x_{3j}),
 \qquad 1\le j\le r,
$$
are pairwise disjoint as well.
For each $1\le j\le r$, we choose an interval
$$
 I_j\in\cI^{(n)}(x_{3j-2},x_{3j})
 \quad\text{such that}\quad |I_j|=L_j.
$$
The intervals $I_1,\ldots,I_r$ are distinct.
Each scale $[2^\nu,2^{\nu+1})$, $\nu\in\Z$, contains the lengths
of at most $B(\cI)$ of these intervals. Retain one triple
per occupied scale. Let $\kappa$ be the least positive integer with
$2^{\kappa-1}\ge18 B(\cI)$. Among the occupied scale indices retain a
largest residue class modulo $\kappa$. This leaves $k$ triples, where
$$
 k\ge\frac{r}{B(\cI)\kappa}\ge\frac{m-2}{3B(\cI)\kappa}.
$$
Write $j'_1,\ldots,j'_k$ for their indices in increasing order of
scale, and put $L'_i=L_{j'_i}$, $d'_i=d_{j'_i}$.
Successive selected lengths satisfy $L'_{i+1}>2^{\kappa-1}L'_i$.
Consequently, by \eqref{eq:lacunary-rounding},
$$
 d'_{i+1}>\tfrac23 L'_{i+1}>
 \tfrac23\,2^{\kappa-1}L'_i\ge12B(\cI) L'_i>3d'_i
 \qquad(1\le i<k).
$$

We next verify that all subset sums of
$d'_1,\ldots,d'_k$ are pairwise distinct.
Indeed, for each $1\le i_0\le k$, the above
inequalities give
$$
 \sum_{i<i_0}d'_i
 \le d'_{i_0}\sum_{h=1}^{i_0-1}3^{-h}
 <\frac12d'_{i_0}.
$$

Let $H_1$ and $H_2$ be two distinct subsets of
$\{1,\ldots,k\}$. Since $H_1\ne H_2$, the set
$$
 (H_1\setminus H_2)\cup(H_2\setminus H_1)
$$
is nonempty. We denote its largest element by $i_0$.
Thus $i_0$ belongs to exactly one of the sets
$H_1$ and $H_2$, whereas each index $i>i_0$ either
belongs to both sets or belongs to neither of them.
Interchanging $H_1$ and $H_2$ if necessary, we may
assume that $i_0\in H_1\setminus H_2$.
Since the contributions of all indices greater
than $i_0$ cancel, we obtain
$$
 \sum_{i\in H_1}d'_i-\sum_{i\in H_2}d'_i
 \ge d'_{i_0}-\sum_{i<i_0}d'_i
 >0.
$$
This shows that the subset sums of
$d'_1,\ldots,d'_k$ are pairwise distinct.

By the definition of $d'_i$, we have
$$
 d'_i=a_{3j'_i}-a_{3j'_i-2},
 \qquad 1\le i\le k.
$$
Since the selected indices $j'_1,\ldots,j'_k$
are distinct, the $2k$ elements
$$
 a_{3j'_i-2},\ a_{3j'_i},
 \qquad 1\le i\le k,
$$
of $A$ are all distinct. Thus the assumptions of
Lemma~\ref{digitcount} are satisfied, and we obtain
\begin{align*}
 3^{-m}\sup_{v\in\Z}R(v,A)
 &\le 3^{-m}3^{m-2k}8^k = \left(\frac89\right)^k \le \left(\frac89\right)^{(m-2)/(3B(\cI)\kappa)}.
\end{align*}
The same estimate holds for $m=1,2$, since
$R(v,A)\le3^m$ for every $v\in\Z$.

We have therefore established the above estimate
for every nonempty finite subset
$A\subseteq\lfloor2^nE\rfloor\setminus\{0\}$,
where $m=\#A$ and $\kappa$ depends only on $B(\cI)$. Since
$$
 \lim_{m\to\infty}
 \left(\left(\frac89\right)^{(m-2)/(3B(\cI)\kappa)}\right)^{1/m}
 =\left(\frac89\right)^{1/(3B(\cI)\kappa)}<1,
$$
Lemma~\ref{count-mom} yields
$$
 \Lambda_t(\lfloor2^nE\rfloor)
 \le C_{B(\cI)}\sqrt{t}
 \qquad(2\le t<\infty).
$$
Since the constant $C_{B(\cI)}$ depends only
on $B(\cI)$, the estimate is uniform
in $n\in\Z$ and independent of the arrangement
of the intervals of $\cI$.
This proves \eqref{eq:lacunary-moments}.
\end{proof}

\section{Littlewood--Paley estimates and the proofs of the main theorems}
\label{sec:deduction}

Until Section~\ref{sec:power}, $\cI$ is a partition of $\R$
into bounded intervals satisfying \eqref{eq:lengths}.
We first deduce the weighted upper square function
estimate from the moment estimates established in
Theorem~\ref{thm:lacunary-line}.
The corresponding lower estimate follows by duality.
We then use Theorem~\ref{abs2} to obtain the unweighted
multiplier inclusions for $V_1(\cI)$ and $V_2(\cI)$,
together with the corresponding quantitative estimates.
The weighted multiplier inclusions, as well as those
for higher orders of variation, are obtained by
applying Lemma~\ref{weightedtransfer} to the
corresponding multiplier inclusions for the classical
dyadic partition $\mathcal D$.

In the unweighted case, given an upper bound on $B(\cI)$,
we denote a uniform bound for the norm of the square
function on $L^p(\R)$ by $\mathsf{A}_p$.

\subsection{The weighted Littlewood--Paley inequality}

As in Section~\ref{sec:fixed}, for $1<p<\infty$
and $w\in A_p(\R)$, we identify the dual of
$L^p(\R,w\,dx)$ with $L^{p'}(\R,\sigma\,dx)$,
where $\sigma=w^{1-p'}$, under the unweighted
integral pairing. We recall that
$\sigma\in A_{p'}(\R)$ and
$$
 [\sigma]_{A_{p'}}=[w]_{A_p}^{1/(p-1)}.
$$

\begin{proof}[Proof of Theorem~\ref{dyadicweighted}]
By the openness properties of Muckenhoupt weights,
we can choose $r\in(1,\min\{p,2\})$ such that
$w\in A_{p/r}(\R)$, where $r$ depends only on
$p$ and $[w]_{A_p}$, and $[w]_{A_{p/r}}$ is
bounded in terms of these two quantities.

Set $t:=r'$ and consider the closed null set
$
 E=\R\setminus\bigcup_{I\in\cI}I^\circ.
$
Let $\cI_E$ denote the family of connected
components of $\R\setminus E$. By the definition
of $E$, we have
$
 \cI_E=\{I^\circ:I\in\cI\},
$
and hence $S^{\cI_E}=S^{\cI}$.

By duality on $\mathbb T$, the constant $D_t(E)$
coincides with the multiscale Zygmund constant
$\mathcal Z^\star(L^r,E)$ introduced in
\cite[Definitions~1.2--1.3 and Remark~1.2.1]{BCDFPV}.
Moreover, by Theorem~\ref{thm:lacunary-line},
$$
 D_t(E)\le C_{B(\cI)}\sqrt{t}.
$$

Applying \cite[Theorem~B, (1.9)--(1.10)]{BCDFPV} with $X=L^r$
and the constant symbol $m\equiv1$, we obtain
that, for every bounded compactly supported
function $f$, there exists a sparse family
$\mathcal S$ of intervals such that
$$
 S^{\cI}f(x)
 \le C_r D_t(E)\sum_{Q\in\mathcal S}
 \langle |f|^r\rangle_Q^{1/r}\mathbf1_Q(x)
 \qquad\text{a.e.}
$$
We recall that sparsity means that there exist
pairwise disjoint measurable sets $F_Q\subseteq Q$,
$Q\in\mathcal S$, such that $|F_Q|\ge\eta|Q|$
for some absolute constant $\eta>0$.

Let $M_1$ denote the uncentred Hardy--Littlewood
maximal operator and set
$$
 M_rf:=(M_1(|f|^r))^{1/r}.
$$
For $f,g\in C_c^\infty(\R)$, integrating the
above sparse bound against $|g|$, we obtain
\begin{align*}
 \int_\R S^{\cI}f\,|g|
 &\le C_{r,B(\cI)}\sum_{Q\in\mathcal S}
 |Q|\langle |f|^r\rangle_Q^{1/r}
     \langle |g|\rangle_Q\\
 &\le C_{r,B(\cI)}\eta^{-1}
 \sum_{Q\in\mathcal S}\int_{F_Q}M_rf\,M_1g\\
 &\le C_{r,B(\cI)}\eta^{-1}
 \int_\R M_rf\,M_1g\\
 &\le C_{r,B(\cI)}
 \|M_rf\|_{p,w}\|M_1g\|_{p',\sigma}\\
 &\le C_{p,B(\cI),[w]_{A_p}}
 \|f\|_{p,w}\|g\|_{p',\sigma}.
\end{align*}
In the last step, we use the boundedness of the
Hardy--Littlewood maximal operator $M_1$ on
$L^{p/r}(\R,w\,dx)$ and $L^{p'}(\R,\sigma\,dx)$,
which follows from $w\in A_{p/r}(\R)$ and
$\sigma\in A_{p'}(\R)$, respectively.
Indeed,
$$
 \|M_rf\|_{p,w}
 =\|M_1(|f|^r)\|_{p/r,w}^{1/r}.
$$
By duality, we obtain the upper estimate in
\eqref{weightedLP} for $f\in C_c^\infty(\R)$.

The lower estimate follows by the same duality
argument as in the proof of the implication
\textup{(i)}$\Rightarrow$\textup{(ii)} of
Theorem~\ref{abs2}, now applied in the weighted
setting. We recall that, by Plancherel's identity,
\begin{equation}\label{pair}
 \langle f,g\rangle
 =\sum_{I\in\cI}\langle S_I f,S_I g\rangle,
 \qquad
 \langle f,g\rangle=\int_\R f\overline g,
\end{equation}
for $f,g\in L^2(\R)$.
The series converges absolutely, since
$$
 \sum_{I\in\cI}\|S_I h\|_2^2=\|h\|_2^2
 \qquad(h\in L^2(\R)).
$$
Thus, for $f,g\in C_c^\infty(\R)$, the
Cauchy--Schwarz inequality in the interval index
and weighted H\"older's inequality give
\begin{align*}
 |\langle f,g\rangle|
 &\le\|S^{\cI}f\|_{p,w}
      \|S^{\cI}g\|_{p',\sigma}\\
 &\le C_{p,B(\cI),[w]_{A_p}}
 \|S^{\cI}f\|_{p,w}\|g\|_{p',\sigma},
\end{align*}
where in the last step we use the upper estimate
at the exponent $p'$ with the weight $\sigma$.
Taking the supremum over all $g\in C_c^\infty(\R)$
with $\|g\|_{p',\sigma}\le1$, we obtain the lower
estimate in \eqref{weightedLP}.

Finally, by density, the map
$$
 f\mapsto(S_I f)_{I\in\cI}
$$
extends to a bounded linear operator from
$L^p(\R,w\,dx)$ into
$L^p(\R,w\,dx;\ell^2(\cI))$, and both estimates
in \eqref{weightedLP} hold for every
$f\in L^p(\R,w\,dx)$.
On $L^2(\R)\cap L^p(\R,w\,dx)$, the coordinates
of this operator agree with the corresponding
$L^2$ projections. This follows from the density
of $C_c^\infty(\R)$ in the intersection equipped
with the sum of the two norms, and Plancherel's
identity.
\end{proof}

Taking $w\equiv1$ in Theorem~\ref{dyadicweighted}
and keeping track of the constants in the duality
argument, we obtain the following consequence.

\begin{corollary}\label{equiv}\label{upperthm}
For every $1<p<\infty$ and $f\in L^p(\R)$,
\begin{equation}\label{upper}
 \mathsf{A}_{p'}^{-1}\|f\|_p
 \le\|S^{\cI}f\|_p
 \le \mathsf{A}_p\|f\|_p.
\end{equation}
Here $\mathsf{A}_p$ can be chosen to depend only on
$p$ and $B(\cI)$.
\end{corollary}

For $1<q<2$, applying Theorem~\ref{abs2} to
\eqref{upper} gives the unweighted multiplier inclusions
for $V_1(\cI)$ and $V_2(\cI)$ throughout $[q,q']$,
with embedding norms at most $C_q\mathsf{A}_q$.

\subsection{Proofs of the multiplier theorems}

We now combine the weighted Littlewood--Paley
inequality established above with
Lemma~\ref{weightedtransfer} to deduce the main
multiplier theorems from the corresponding results
for the classical dyadic partition $\mathcal D$.

\begin{proof}[Proof of Theorem~\ref{newkurtz}]

By Kurtz's weighted multiplier theorem
\cite[Theorem~2]{Kurtz}, we have the continuous
inclusion
$$
 V_1(\mathcal D)\hookrightarrow\mathcal M_p(\R,w)
 \qquad(1<p<\infty,\ w\in A_p(\R)).
$$
Theorem~\ref{dyadicweighted} gives the upper square
function estimates on $L^p(\R,w\,dx)$ and
$L^{p'}(\R,\sigma\,dx)$ required in
Lemma~\ref{weightedtransfer}.
Applying this lemma with $s=1$, we obtain
the desired inclusion.
\end{proof}

\begin{proof}[Proof of Theorem~\ref{newkrol}]
For the classical dyadic partition $\mathcal D$,
the asserted continuous inclusions are precisely
those established in parts \textup{(i)} and
\textup{(ii)} of \cite[Theorem~A, p.~808]{Krol}.
As in Lemma~\ref{weightedtransfer}, we denote
the order of variation by $s=q$ and write $K_{p,s}(w)$
for the norm of the corresponding inclusion
$$
 V_s(\mathcal D)\hookrightarrow\mathcal M_p(\R,w).
$$

In case \textup{(i)}, we have $w\in A_{p/s}(\R)$,
whereas in case \textup{(ii)}, $w\in A_{p/2}(\R)$.
In either case, by the monotonicity of the
Muckenhoupt classes, we have $w\in A_p(\R)$.
Consequently, Theorem~\ref{dyadicweighted} gives
the upper square function estimates
$$
 \|S^{\cI}f\|_{p,w}\le A\|f\|_{p,w},
 \qquad
 \|S^{\cI}g\|_{p',\sigma}
 \le A^*\|g\|_{p',\sigma}
$$
required in Lemma~\ref{weightedtransfer}.
Applying this lemma, we obtain
$$
 \|m\|_{\mathcal M_p(\R,w)}
 \le 3c_pAA^*K_{p,s}(w)\|m\|_{V_s(\cI)}
 \qquad(m\in V_s(\cI)).
$$
Since $A$ and $A^*$ can be chosen to depend only
on $p$, $B(\cI)$ and $[w]_{A_p}$,
the norm of the inclusion is bounded uniformly
over partitions with a prescribed upper bound on $B(\cI)$.

If the lengths of the intervals of $\cI$ are
integer powers of two and each length occurs
at most twice, the factor $3$ in the above
estimate can be omitted, by
Lemma~\ref{weightedtransfer}.

In particular, the passage from $\mathcal D$
to $\cI$ requires no additional assumptions
on the weight. The reverse H\"older condition
in \textup{(ii)} is therefore the same as in
the corresponding dyadic theorem.
For $p=2$, this condition reduces to $s_w>s/2$,
since $(1-2\beta_s)^{-1}=s/2$.
\end{proof}

\subsection{The periodic Littlewood--Paley inequality}

We now prove the periodic
Littlewood--Paley inequality stated in
Proposition~\ref{prop:lacunary-torus}.
The direct transference argument below shows that
the constants in the corresponding inequalities
on $\R$ and $\mathbb T$ can be chosen to be the same.

\begin{proof}[Proof of Proposition~\ref{prop:lacunary-torus}]
For each block $Q=\{a,a+1,\ldots,b\}\in\mathcal B$,
we set
$$
 I_Q:=(a-\tfrac12,b+\tfrac12).
$$
The family $\cI:=\{I_Q:Q\in\mathcal B\}$ is a
partition of $\R$. Since $|I_Q|=\#Q$ for every
$Q\in\mathcal B$, we have $B(\cI)=B(\mathcal B)$.
Hence \eqref{eq:lacunary-line} holds for $\cI$.

Let $P$ be a trigonometric polynomial, regarded
as a $1$-periodic function on $\R$.
We choose a nonzero Schwartz function $\phi$
such that
$$
 \operatorname{supp}\widehat\phi
 \subset(-1/4,1/4),
$$
and, for $0<\varepsilon\le1$, we set
$$
 F_\varepsilon(x):=\phi(\varepsilon x)P(x).
$$
Since
$$
 \big(\phi(\varepsilon\,\cdot)e(m\,\cdot)\big)^{\wedge}
 (\xi)
 =\frac1\varepsilon
 \widehat\phi\left(\frac{\xi-m}{\varepsilon}\right),
$$
the Fourier transform of
$\phi(\varepsilon\,\cdot)e(m\,\cdot)$ is supported
in $(m-1/4,m+1/4)$, and hence in $I_Q$ whenever
$m\in Q$.
It follows that, for every $Q\in\mathcal B$,
$$
 S_{I_Q}F_\varepsilon(x)
 =\phi(\varepsilon x)P_QP(x).
$$
Consequently,
$$
 S^{\cI}F_\varepsilon(x)
 =|\phi(\varepsilon x)|
 S^{\mathcal B}_{\mathbb T}P(x).
$$
Note that, since $P$ is a trigonometric polynomial,
only finitely many of the projections $P_QP$
are nonzero.

We use the elementary averaging identity
\begin{equation}\label{eq:periodic-averaging}
 \lim_{\varepsilon\downarrow0}
 \varepsilon\int_\R|\phi(\varepsilon x)|^pH(x)\,dx
 =
 \|\phi\|_{L^p(\R)}^p
 \int_{\mathbb T}H(t)\,dt,
\end{equation}
valid for every continuous $1$-periodic function $H$.
Indeed, after the change of variable
$y=\varepsilon x$, the integral on the left-hand
side takes the form
$$
 \int_\R|\phi(y)|^pH(y/\varepsilon)\,dy.
$$
For $H=e(m\,\cdot)$ with $m\in\Z\setminus\{0\}$,
the required convergence follows from the
Riemann--Lebesgue lemma, whereas for $m=0$
the identity is immediate.
By linearity, \eqref{eq:periodic-averaging} holds
for trigonometric polynomials, and the general
case follows by uniform approximation.

Applying \eqref{eq:periodic-averaging} with
$H=|P|^p$ and $H=|S^{\mathcal B}_{\mathbb T}P|^p$,
we obtain
$$
 \lim_{\varepsilon\downarrow0}
 \varepsilon^{1/p}\|F_\varepsilon\|_{L^p(\R)}
 =
 \|\phi\|_{L^p(\R)}\|P\|_{L^p(\mathbb T)}
$$
and
$$
 \lim_{\varepsilon\downarrow0}
 \varepsilon^{1/p}
 \|S^{\cI}F_\varepsilon\|_{L^p(\R)}
 =
 \|\phi\|_{L^p(\R)}
 \|S^{\mathcal B}_{\mathbb T}P\|_{L^p(\mathbb T)}.
$$
On the other hand, by \eqref{eq:lacunary-line},
$$
 C_{p,B(\mathcal B)}^{-1}\|F_\varepsilon\|_{L^p(\R)}
 \le\|S^{\cI}F_\varepsilon\|_{L^p(\R)}
 \le C_{p,B(\mathcal B)}\|F_\varepsilon\|_{L^p(\R)}.
$$
Multiplying these inequalities by $\varepsilon^{1/p}$,
letting $\varepsilon\downarrow0$ and dividing by
$\|\phi\|_{L^p(\R)}$, we obtain
\eqref{eq:lacunary-torus} for trigonometric
polynomials.

Finally, by density, the linear map
$
 P\mapsto(P_QP)_{Q\in\mathcal B}
$
extends to a bounded linear operator from
$L^p(\mathbb T)$ into
$L^p(\mathbb T;\ell^2(\mathcal B))$, and both
inequalities in \eqref{eq:lacunary-torus} hold
for every $f\in L^p(\mathbb T)$. Since each block $Q$ is finite, the coordinates
of this extension are given by
$
 P_Qf=\sum_{m\in Q}\widehat f(m)e(m\,\cdot).
$
\end{proof}

\subsection{The exact range for power weights}
\label{sec:power}

\begin{proof}[Proof of Theorem~\ref{thm:power}]
We first prove sufficiency for $\mathcal D$.
For $s=1$, it follows from Kurtz's theorem.
For $s>1$, put
$$
 u=\frac1p,\qquad v=\frac{1+\alpha}{p},\qquad
 \delta=\frac1s,\qquad
 a=\max(0,1/2-\delta),\quad b=1-a,\quad c=a+\delta.
$$
Here $0<u,v<1$.
We first obtain the embedding on the open square
$Q=(a,c)^2$.
When $1<s\le2$, this is $(0,\delta)^2$, so
$p>s$ and $-1<\alpha<p/s-1$.
Thus $w_\alpha\in A_{p/s}$ and
Theorem~\ref{newkrol}\textup{(i)} applies.

When $s>2$, we have $a=1/2-\delta$ and $c=1/2$.
Hence $2<p<1/a$ and $w_\alpha\in A_{p/2}$.
For $\alpha\ge0$, the reverse H\"older exponent
$s_{w_\alpha}$ is infinite.
For $-1<\alpha<0$, it equals $-1/\alpha$, as follows
by integration near the origin and comparison with
a constant on intervals whose distance from the
origin exceeds their length.
In the latter case, the inequality $v>a$ gives
$$
 s_{w_\alpha}>(1-pa)^{-1}.
$$
Theorem~\ref{newkrol}\textup{(ii)} therefore gives
the embedding on $Q$.

The passage to the dual space sends $(u,v)$ to
$(1-u,1-v)$, and complex conjugation preserves $V_s$.
Thus the estimate also holds on $Q^*=(1-c,b)^2$.
For a fixed symbol, interpolation with change of
measures \cite{SteinWeiss}, in the form of
\cite[Lemma~4]{KW}, gives the estimate throughout
the convex hull of these two squares.
Indeed, the interpolation formulas
$$
 \frac1p=\frac{1-\theta}{p_0}+\frac{\theta}{p_1},
 \qquad
 \frac{\alpha}{p}
 =(1-\theta)\frac{\alpha_0}{p_0}
 +\theta\frac{\alpha_1}{p_1}
$$
show that both $u$ and $v$ vary affinely with the
interpolation parameter $\theta$.
The convex hull of $Q$ and $Q^*$ is the union of
the squares $(d,d+\delta)^2$ over
$a\le d\le b-\delta$.
These squares are diagonal translates of $Q$
between $Q$ and $Q^*$.
A point belongs to this union precisely when
$$
 a<u,v<b,\qquad |u-v|<\delta.
$$
These inequalities are equivalent to
\eqref{eq:powerregion} within the stated $A_p$ range.

For an arbitrary partition $\cI$, the two upper
square function estimates now give the asserted
embedding by Lemma~\ref{weightedtransfer},
including the case $s=1$.
Conversely, the embedding gives uniform multiplier
bounds for the symbols
$$
 \sum_{I\in F}\varepsilon_I\mathbf1_I,
$$
where $F\subset\cI$ is finite and
$\varepsilon_I\in\{-1,1\}$, since their $V_s$ norms
are at most one.
Since these symbols are real-valued, duality gives
the same bounds on $L^{p'}(\R,\sigma)$.
On each of the two spaces, Khintchine's inequality,
followed by exhaustion of $\cI$ by finite subfamilies,
gives the required upper square function estimate,
as in the proof of Theorem~\ref{abs2}.
Under condition \eqref{eq:lengths}, both estimates
follow from Theorem~\ref{dyadicweighted}.

It remains to prove the necessity of the three
strict numerical inequalities in \eqref{eq:powerregion}
for $s>1$.
Fix an open interval $J$ whose closure is compactly
contained in the interior of a prescribed member
of $\cI$.
Choose $\widehat f\in C_c^\infty(J)$ with $f(0)=1$,
and $\chi\in C_c^\infty(J)$ equal to one on
$\operatorname{supp}\widehat f$.
In the two constructions below, we set $m=\chi g$,
where $g$ is bounded and H\"older continuous of
order $\delta$.
Then $m\in V_s(\cI)$.
Indeed, since $\delta s=1$, for every increasing
finite sequence $x_0,\ldots,x_N$ in $\overline J$,
we have
$$
 \sum_{i=1}^N|m(x_i)-m(x_{i-1})|^s
 \le [m]_{C^\delta}^s
      \sum_{i=1}^N(x_i-x_{i-1})
 \le [m]_{C^\delta}^s|J|.
$$
Points outside $J$ can be projected onto its
endpoints, where $m=0$.

Both constructions use trigonometric series with
terms $b_n e(-Ln\xi)$, $n\in K\subseteq\{1,2,\ldots\}$,
converging uniformly when summed in the blocks
specified below.
In each case,
$$
 |b_n|\asymp(1+n)^{-\beta}\qquad(n\in K),
$$
with fixed $\beta>0$ and constants independent of
the positive integer $L$.
Choose $\eta>0$ such that $|f(y)|\ge1/2$ for
$|y|\le\eta$.
Since
$$
 \frac{|b_k|}{|b_n|}
 \le C(1+|k-n|)^\beta\qquad(k,n\in K)
$$
and $f$ is rapidly decreasing, we can fix
$L>2\eta+1$ sufficiently large that
$$
 C\sum_{j\in\Z\setminus\{0\}}(1+|j|)^\beta
 \sup_{|y|\le\eta}|f(y+Lj)|<1/4.
$$
At $Ln+y$, Fourier inversion gives
$$
 T_mf(Ln+y)
 =\sum_{k\in K}b_k f(y+L(n-k)).
$$
Indeed, the block sums converge uniformly on the
Fourier side, and the translated terms are
absolutely summable at each such point.
For $n\in K$ and $|y|\le\eta$, the term with $k=n$
therefore gives
$$
 |T_mf(Ln+y)|\ge |b_n|/4.
$$
Integration over the disjoint intervals
$[Ln-\eta,Ln+\eta]$, $n\in K$, yields
\begin{equation}\label{eq:powerpackets}
 \|T_mf\|_{p,w_\alpha}^{p}
 \gtrsim_{p,\alpha,L,\eta}
 \sum_{n\in K}|b_n|^p n^\alpha.
\end{equation}

First, we take
$$
 g(\xi)=\sum_{j\ge0}2^{-j\delta}e(-L2^j\xi).
$$
The series converges uniformly, and its increments
satisfy
\begin{align*}
 |g(\xi+h)-g(\xi)|
 &\lesssim
 \sum_{j\ge0}2^{-j\delta}
       \min(1,L2^j|h|)\\
 &\lesssim_\delta (L|h|)^\delta,
\end{align*}
by summing separately over the indices for which
$2^jL|h|\le1$ and $2^jL|h|>1$.
Thus $g$ is H\"older continuous of order $\delta$.
The sum in \eqref{eq:powerpackets} is
$$
 \sum_{j\ge0}2^{j(\alpha-p\delta)},
$$
which diverges whenever $v-u\ge\delta$, including
equality.
Applying the same construction on the dual space
and conjugating the resulting symbol excludes
$u-v\ge\delta$.

For the second construction, let $P_0=Q_0=1$
and define the Rudin--Shapiro polynomials recursively by
$$
 \begin{aligned}
 P_{j+1}(z)&=P_j(z)+z^{2^j}Q_j(z),\\
 Q_{j+1}(z)&=P_j(z)-z^{2^j}Q_j(z).
 \end{aligned}
$$
For $N=2^j$, all coefficients of $P_j$ and $Q_j$
in degrees $0,\ldots,N-1$ belong to $\{-1,1\}$.
On the unit circle, we have
$$
 |P_j(z)|^2+|Q_j(z)|^2=2N
$$
by induction.
We set
$$
 g(\xi)=\sum_{j\ge0}(2^j)^{-1/2-\delta}
 e(-L2^j\xi)P_j\bigl(e(-L\xi)\bigr).
$$
The block corresponding to $N=2^j$ has supremum
norm at most $\sqrt2\,N^{-\delta}$.
By Bernstein's inequality for trigonometric
polynomials, its derivative has supremum norm
at most $CLN^{1-\delta}$.
The same geometric summation as above gives
uniform convergence and H\"older continuity of
order $\delta$.
For $N\le n<2N$, the coefficients have modulus
$N^{-1/2-\delta}$.
Summing \eqref{eq:powerpackets} over the blocks,
we obtain
$$
 \|T_mf\|_{p,w_\alpha}^{p}
 \gtrsim
 \sum_{j\ge0}(2^j)^{1+\alpha-p(1/2+\delta)}.
$$
This series diverges whenever $v\ge1/2+\delta$,
and duality excludes $v\le1/2-\delta$.

Finally, every bounded Fourier multiplier on
$L^p(\R,w_\alpha)$ is also bounded on unweighted
$L^p(\R)$, with at most the same norm.
Indeed, given $h\in C_c^\infty(\R)$, we apply
the weighted multiplier estimate to $h(\cdot-R)$,
where $R>0$.
By translation invariance of $T_m$, a change of
variables and division by $R^\alpha$ give
$$
 \int_\R |T_mh(x)|^p|1+x/R|^\alpha\,dx
 \le
 \|m\|_{\mathcal M_p(\R,w_\alpha)}^p
 \int_\R |h(x)|^p|1+x/R|^\alpha\,dx.
$$
The weight $|1+x/R|^\alpha$ tends uniformly to one
on $\operatorname{supp}h$ as $R\to\infty$.
Fatou's lemma on the left-hand side therefore gives
$$
 \|T_mh\|_p
 \le \|m\|_{\mathcal M_p(\R,w_\alpha)}\|h\|_p.
$$
By density, $T_m$ extends to a bounded operator
on $L^p(\R)$.
This extension agrees with the original multiplier
operator on Schwartz functions, by simultaneous
approximation in $L^2(\R)$ and $L^p(\R)$.
Using the second construction and its dual with
$\alpha=0$, we thus exclude $|u-1/2|\ge\delta$
for every power weight under consideration.
In each case, conjugation preserves the chosen
compact support.
\end{proof}

\section{Other interval partitions}\label{sec:examples}

Condition \eqref{eq:lengths} is not
necessary for the weighted Littlewood--Paley inequality
or for the multiplier inclusions established in the
preceding sections.
For partitions of $\Z$, Edwards and Gaudry
\cite[Theorem~8.5.2]{EG} showed that the common refinement of the
partitions with positive endpoints $2^k$ and $3^m$ gives a
Littlewood--Paley decomposition of $L^p(\mathbb T)$ for every
$1<p<\infty$. The positive endpoints do not form a Hadamard sequence.
Each positive dyadic block is cut at most once, and the ratios of
certain distinct block lengths tend to one.
Indeed, since $\log_2 3$ is irrational, we may choose $k,m\to\infty$
with $3^m/2^k\to3/2$. The two block lengths $3^m-2^k$ and
$2^{k+1}-3^m$ are then distinct for all sufficiently large $m$,
and their ratio tends to one.

In Example~\ref{ex:perfect-partition} we construct a partition of
$\R$ for which the weighted Littlewood--Paley and multiplier estimates
remain valid, although the number of distinct interval lengths in
$[h,2h)$ is unbounded as $h$ varies over $(0,\infty)$.
The closure of its set of endpoints contains a nonempty perfect set.
We then consider partitions containing arbitrarily long
blocks of consecutive intervals of comparable lengths.

\subsection{A partition with a perfect subset of its closed endpoint set}
\label{appendix-perfect}

\begin{example}\label{ex:perfect-partition}
There exists a partition $\cJ$ of $\R$ into
bounded intervals such that the closure of its set
of endpoints contains a nonempty perfect set and
$$
 \sup_{h>0}
 \#\{|J|:J\in\cJ,\ h\le |J|<2h\}=\infty.
$$
Nevertheless, for every $1<p<\infty$ and
$w\in A_p(\R)$,
$$
 \|S^{\cJ}f\|_{p,w}
 \asymp_{p,[w]_{A_p}}\|f\|_{p,w}
 \qquad(f\in L^p(\R,w\,dx)).
$$
Moreover, the multiplier inclusions of
Theorems~\ref{newkurtz} and~\ref{newkrol}
hold with $\cJ$ in place of $\cI$.
\end{example}

\begin{proof}
Let $(d_n)_{n\ge1}$ be an enumeration without
repetitions of the dyadic rationals in $(0,1)$.
Set
$$
 a_n:=\sum_{d_j<d_n}2^{-j},
 \qquad I_n:=(a_n,a_n+2^{-n}).
$$
If $d_n<d_l$, then
$$
 a_l-a_n-2^{-n}
 =\sum_{d_n<d_j<d_l}2^{-j}>0,
$$
by the density of the dyadic rationals in $(0,1)$.
Thus the intervals $I_n$ are pairwise disjoint,
occur in the same order as the corresponding
dyadic rationals, and no two of them share an
endpoint. Since their lengths sum to one, the set
$$
 K:=[0,1]\setminus\bigcup_{n\ge1}I_n
$$
is compact and has measure zero. An isolated point of $K$ in $(0,1)$ would be a common endpoint of two of the intervals $I_n$.
Similarly, the isolation of $0$ or $1$ would imply
the existence of a first or last interval in the
ordering of the $I_n$ from left to right.
These possibilities are excluded by the density
of the dyadic rationals in $(0,1)$.
Hence $K$ is perfect. Moreover, since $K$ has empty
interior, the endpoints of the intervals $I_n$
are dense in $K$.

We divide $(-\infty,0)$ into consecutive intervals
of lengths $4^j$, $j\ge0$, starting at $0$ and
proceeding to the left. Similarly, we divide
$(1,\infty)$ into consecutive intervals of lengths
$2\cdot4^j$, $j\ge0$, starting at $1$ and proceeding
to the right. Together with the intervals $I_n$, these intervals
form a partition $\mathcal P$ of $\R$.
The lengths of the intervals in $(0,1)$ are
the negative integer powers of two, while those
on the left and right half-lines are the nonnegative
even and the positive odd integer powers of two,
respectively. Thus $\mathcal P$ contains exactly
one interval of each length $2^k$, $k\in\Z$, and $B(\mathcal P)=1$.

We now refine $\mathcal P$ by subdividing each
interval $I_n$ into two subintervals.
For $m\ge0$ and $n=2^m+j$, $0\le j<2^m$, set
$$
 h_m:=2^{-2^{m+1}},
 \qquad
 \delta_n:=h_m(1+j/2^m).
$$
Since $n\le2^{m+1}-1$, we have
$$
 0<\delta_n<2h_m\le2^{-n}=|I_n|.
$$
Thus we may subdivide $I_n$ at the point
$a_n+\delta_n$. We leave all the exterior
intervals unchanged and denote the resulting
partition by $\cJ$.

The partition $\cJ$ retains all the
endpoints of $\mathcal P$, so the closure of
its set of endpoints contains $K$.
Moreover, for every $m\ge0$, it contains $2^m$
intervals of pairwise distinct lengths
$$
 h_m(1+j/2^m),
 \qquad 0\le j<2^m,
$$
all belonging to $[h_m,2h_m)$.
This establishes the asserted geometric
properties of $\cJ$.

Fix $1<p<\infty$ and $w\in A_p(\R)$.
We note that Lemma~\ref{cuts} remains valid
on $L^p(\R,w\,dx)$, with a constant
$B_{p,[w]_{A_p}}$ depending only on $p$ and
$[w]_{A_p}$. Indeed, its proof carries over
to the weighted setting by the boundedness
of the Hilbert transform on $L^p(\R,w\,dx)$
and the fact that modulation
preserves absolute values.

For each $I\in\mathcal P$, let $\cJ_I$
be the family of subintervals of $I$ belonging
to $\cJ$. Since $\#\cJ_I\le2$
and $S_JS_I=S_J$ for $J\in\cJ_I$,
the weighted version of Lemma~\ref{cuts} gives
\begin{align*}
 \|S^{\cJ}f\|_{p,w}
 &=
 \left\|\left(
 \sum_{I\in\mathcal P}\sum_{J\in\cJ_I}
 |S_JS_I f|^2
 \right)^{1/2}\right\|_{p,w}\\
 &\le B_{p,[w]_{A_p}}
 \left\|\left(
 \sum_{I\in\mathcal P}\#\cJ_I\,|S_I f|^2
 \right)^{1/2}\right\|_{p,w}\\
 &\le\sqrt2\,B_{p,[w]_{A_p}}
 \|S^{\mathcal P}f\|_{p,w},
\end{align*}
where we first apply Lemma~\ref{cuts} to finite
subfamilies and then pass to the limit by
monotone convergence. Conversely, since
$$
 S_I f=\sum_{J\in\cJ_I}S_J f
 \qquad(I\in\mathcal P),
$$
the Cauchy--Schwarz inequality gives
$$
 S^{\mathcal P}f\le\sqrt2\,S^{\cJ}f
$$
pointwise. Combining these estimates with
Theorem~\ref{dyadicweighted} applied to
$\mathcal P$, we obtain
$$
 \|S^{\cJ}f\|_{p,w}
 \asymp_{p,[w]_{A_p}}\|f\|_{p,w}.
$$

Applying the upper square function estimate
also on $L^{p'}(\R,\sigma\,dx)$, where
$\sigma=w^{1-p'}$, we may use
Lemma~\ref{weightedtransfer} together with
the same dyadic multiplier theorems as in
the proofs of Theorems~\ref{newkurtz}
and~\ref{newkrol}. This gives the asserted
multiplier inclusions.
\end{proof}

\subsection{A necessary condition for square function boundedness}

For partitions of $\Z$, Edwards and Gaudry tested
the lower Littlewood--Paley inequality on Dirichlet
kernels to obtain a necessary estimate for finite
blocks of consecutive intervals. In particular,
they showed that the Littlewood--Paley property
fails if the successive block lengths satisfy
$n_j-n_{j-1}\sim aj^\alpha$, where $a,\alpha>0$;
see \cite[Theorem~8.5.4 and Corollary~8.5.5]{EG}.
The corresponding estimate on the line for initial
blocks of intervals appears in
\cite[Remark~11]{Krol}.

The following proposition gives a necessary
condition for the boundedness of the square
function on $L^q(\R)$, $1<q<2$, in terms of the
lengths of the intervals between any two points of the closed
endpoint set. Applied to the
partitions considered in
\cite[Remark~11, pp.~823--824]{Krol}, it yields
the failure of the upper square function estimate
for every $1<q<2$.

\begin{proposition}\label{prop:slow}
\textup{(i)} Let $\cI$ be a partition of $\R$ into bounded
intervals with closed endpoint set $E$. Suppose that $S^{\cI}$
is bounded on $L^q(\R)$ for some $1<q<2$, with norm $\mathsf A_q$.
For any $x<y$ in $E$, let $\mathcal F(x,y)=\{I\in\cI:I^\circ\subset(x,y)\}$.
Then
\begin{equation}\label{block}
 (y-x)^{2/q}\le\mathsf A_q^2\sum_{I\in\mathcal F(x,y)}|I|^{2/q},
 \qquad
 \max_{I\in\mathcal F(x,y)}|I|\ge
       \mathsf A_q^{-2q/(2-q)}(y-x).
\end{equation}

\textup{(ii)} Let $0<a_0<a_1<\cdots$ tend to infinity, and let
$\cI_a$ consist of $(-a_0,a_0)$, the intervals $(a_{j-1},a_j)$
and their reflections, $j\ge1$. Write $d_j=a_j-a_{j-1}$.
Suppose that, for some $\lambda>1$ and some
increasing function $\psi\in C^1([0,\infty))$
with $\psi'(s)\to0$ as $s\to\infty$,
\begin{equation}\label{growth}
 a_{j+1}-a_j\asymp\lambda^{\psi(j)}
 \qquad(j\to\infty).
\end{equation}
Then $S^{\cI_a}$ is unbounded on $L^q(\R)$
for every $1<q<2$.
\end{proposition}

\begin{proof}
Put $p=q/(q-1)>2$. For a bounded interval $I$
with midpoint $b$, set $u_I:=(\mathbf1_I)^\vee$.
Then
$$
 u_I(x)=e^{2\pi i bx}
 \frac{\sin(\pi|I|x)}{\pi x},
$$
and a change of variable gives
\begin{equation}\label{eq:interval-kernel-norm}
 \|u_I\|_p=c_p|I|^{1/q},
 \qquad
 c_p:=\left\|\frac{\sin(\pi x)}{\pi x}\right\|_p.
\end{equation}

For \textup{(i)}, put $J=(x,y)$ and $\mathcal F=\mathcal F(x,y)$.
Since $E$ has measure zero, $\sum_{I\in\mathcal F}\mathbf1_I=\mathbf1_J$
almost everywhere, with convergence in $L^2$. Thus
$\langle u_J,g\rangle=\sum_{I\in\mathcal F}\langle u_I,S_Ig\rangle$
for Schwartz $g$. By Cauchy--Schwarz, H\"older's inequality and the
upper square function estimate,
$$
 |\langle u_J,g\rangle|\le \mathsf A_q\|g\|_q
 \left\|\left(\sum_{I\in\mathcal F}|u_I|^2\right)^{1/2}\right\|_p
 \le \mathsf A_q\|g\|_q\left(\sum_{I\in\mathcal F}\|u_I\|_p^2\right)^{1/2},
$$
where the last step uses $p/2>1$. The sum is finite by
\eqref{eq:interval-kernel-norm} and $\sum_{I\in\mathcal F}|I|=|J|$.
Duality and \eqref{eq:interval-kernel-norm} give the first inequality
in \eqref{block}. The second follows by bounding the sum by
$|J|(\max_{I\in\mathcal F}|I|)^{2/q-1}$. The maximum exists since
the family of positive lengths has positive finite sum.
Taking $x=a_0$ and $y=a_k$ in the symmetric example below also gives
the initial-block estimate in \cite[Remark~11]{Krol}, since
$a_k\le(1+a_0/d_1)(a_k-a_0)$.

To prove \textup{(ii)}, we show that \eqref{growth}
implies the existence of arbitrarily long blocks
of consecutive intervals whose lengths are
comparable, with a uniform constant. By \eqref{growth}, there exist constants
$0<c\le C_0<\infty$ such that
$$
 c\lambda^{\psi(j-1)}
 \le d_j
 \le C_0\lambda^{\psi(j-1)}
$$
for all sufficiently large $j$. Fix a positive integer $N$. Since $\psi'(s)\to0$
as $s\to\infty$, we can choose $m$ sufficiently
large that the above estimates hold for every
$m<j\le m+N$ and
$$
 N\sup_{s\ge m}|\psi'(s)|\le\log_\lambda2.
$$
By the monotonicity of $\psi$ and the mean value
theorem, we have
$$
 0\le\psi(j-1)-\psi(m)\le\log_\lambda2
 \qquad(m<j\le m+N).
$$
Consequently, setting $D:=\lambda^{\psi(m)}$,
we obtain
$$
 cD\le d_j\le2C_0D
 \qquad(m<j\le m+N).
$$

Suppose now that $S^{\cI_a}$ is bounded on
$L^q(\R)$ for some $1<q<2$, with norm $\mathsf{A}_q$.
Applying \eqref{block} with $x=a_m$, $y=a_{m+N}$, we obtain
$$
 (NcD)^{2/q}
 \le\left(\sum_{j=m+1}^{m+N}d_j\right)^{2/q}
 \le \mathsf{A}_q^2N(2C_0D)^{2/q}.
$$
Hence
$$
 N^{2/q-1}\le \mathsf{A}_q^2(2C_0/c)^{2/q}.
$$
Since $2/q-1>0$ and the right-hand side is
independent of $N$, this contradicts the
arbitrariness of $N$.
\end{proof}

The proof of Proposition~\ref{prop:slow} shows
more generally that the existence of arbitrarily
long blocks of consecutive intervals whose
lengths are comparable, with a uniform constant,
implies the failure of the upper square function
estimate for every $1<q<2$. The common scale
of the lengths in such a block may be arbitrarily
large. In particular, taking
$$
 \psi(s)=\frac{s}{\log(e+s)}
$$
in \eqref{growth} gives an example in which
the interval lengths tend to infinity.

For the partitions in part \textup{(ii)} of
Proposition~\ref{prop:slow}, the associated
closed endpoint sets $E$ satisfy
$$
 D_t(E)=\infty\qquad(2<t<\infty).
$$
Indeed, if $D_t(E)<\infty$ for some $2<t<\infty$,
the sparse domination result used in the proof
of Theorem~\ref{dyadicweighted}, with $r=t'$,
would imply the boundedness of $S^{\cI_a}$
on $L^q(\R)$ for every $t'<q<2$, contradicting
Proposition~\ref{prop:slow}.

Furthermore, by the equivalence of conditions
\textup{(i)}, \textup{(iii)} and \textup{(iv)}
in Theorem~\ref{abs2}, neither of the multiplier
inclusions
$$
 V_1(\cI_a)\hookrightarrow\mathcal M_q(\R),
 \qquad
 V_2(\cI_a)\hookrightarrow\mathcal M_q(\R)
$$
holds for any $1<q<2$.

\begin{remark}
The assumption that $\cI$ is a partition of $\R$
is essential for the uniform upper estimate
in \eqref{upper} when $1<p<2$.
Indeed, this estimate does not extend uniformly
to families of pairwise disjoint intervals of
distinct dyadic lengths, even when restricted
to functions whose Fourier transforms are
supported in the union of the intervals.

To see this, fix $N\ge1$ and, for $B>2^N$, consider
the family
$$
 \cI_{N,B}:=\{I_j:0\le j<N\},
 \qquad I_j:=(jB,jB+2^j).
$$
Choose a nonzero Schwartz function $\phi$ with
$\operatorname{supp}\widehat\phi\subset(0,1)$
and set
$$
 D_N(x):=\sum_{j=0}^{N-1}e(jx),
 \qquad f_B(x):=\phi(x)D_N(Bx).
$$
Since
$$
 \operatorname{supp}
 \big(\phi\,e(jB\,\cdot)\big)^\wedge
 \subseteq I_j,
 \qquad 0\le j<N,
$$
we have
$$
 S_{I_j}f_B(x)=\phi(x)e(jBx)
 \qquad(0\le j<N),
$$
and hence
$$
 S^{\cI_{N,B}}f_B=\sqrt N\,|\phi|.
$$
On the other hand, by the periodic averaging
identity \eqref{eq:periodic-averaging},
$$
 \lim_{B\to\infty}\|f_B\|_p
 =\|\phi\|_p\|D_N\|_{L^p(\mathbb T)}.
$$
Combining these identities with the classical
estimate for the $L^p(\mathbb T)$ norm of the
one-sided Dirichlet kernel, we obtain
$$
 \lim_{B\to\infty}
 \frac{\|S^{\cI_{N,B}}f_B\|_p}{\|f_B\|_p}
 =\frac{\sqrt N}{\|D_N\|_{L^p(\mathbb T)}}
 \asymp_p N^{1/p-1/2}.
$$
Since $1<p<2$, the last expression tends to
infinity as $N\to\infty$.
\end{remark}

\subsection{The role of the arrangement of intervals}
\label{sec:arrangements}

\begin{proof}[Proof of Theorem~\ref{thm:allorders}]
For every partition $\cJ$ with the same interval lengths
as $\cI$, we have $B(\cJ)=B(\cI)$.
Thus Theorem~\ref{dyadicweighted} gives
\textup{(i)}$\Rightarrow$\textup{(ii)}, and
Theorems~\ref{newkurtz} and~\ref{newkrol} give the
asserted uniform multiplier inclusions.
Taking $w=1$ gives
\textup{(ii)}$\Rightarrow$\textup{(iii)}.

To prove the converse, suppose that $B(\cI)=\infty$.
Removing finitely many intervals preserves the
unboundedness of the counts in \eqref{eq:lengths}.
We may therefore choose pairwise disjoint finite
subfamilies $\mathcal F_j\subset\cI$, $j\ge1$,
each consisting of $j$ intervals with lengths in
$[h_j,2h_j)$ for some $h_j>0$.
We treat each $\mathcal F_j$ as a single block of
length $\sum_{I\in\mathcal F_j}|I|$ and each remaining
interval as a one-interval block.
The sum of the block lengths is infinite, since
$\sum_{I\in\cI}|I|=\infty$.
We divide an enumeration of the blocks into successive
finite groups, each of total length at least one.
Starting at zero, we place alternate groups on the
two half-lines, proceeding outwards on each side.
We then subdivide each block corresponding to
$\mathcal F_j$ into intervals of the original lengths.
Since each group consists of finitely many intervals
and has total length at least one, this gives a
locally finite partition $\cJ$ of $\R$ with the same
interval lengths as $\cI$.

If $\mathsf A_q$ is an upper square function bound
for $\cJ$, then the block of $j$ consecutive intervals
with lengths in $[h_j,2h_j)$ gives, by \eqref{block},
$$
 \mathsf A_q\ge 2^{-1/q}j^{1/q-1/2},
 \qquad 1<q<2.
$$
Letting $j\to\infty$, we conclude that $S^{\cJ}$
is unbounded on $L^q(\R)$ for every $1<q<2$.
If $\cJ$ had the property $\mathrm{LP}(p)$ for
some $p>2$, its lower estimate applied to
$$
 T_\varepsilon f
 :=\sum_{I\in F}\varepsilon_I S_I f,
$$
where $F\subset\cJ$ is finite and
$\varepsilon_I\in\{-1,1\}$, together with
$S^{\cJ}(T_\varepsilon f)\le S^{\cJ}f$
and Rubio de Francia's inequality, would give
uniform bounds for these finite sign multipliers
on $L^p(\R)$.
By duality and Khintchine's inequality, this would
imply the boundedness of $S^{\cJ}$ on $L^{p'}(\R)$,
a contradiction.
By Plancherel's identity, $\cJ$ has the property
$\mathrm{LP}(2)$.

If all interval lengths are integers, the same
construction, starting at an integer boundary,
gives a partition of $\Z$ into finite blocks of
consecutive integers with the prescribed cardinalities.
Recall that the one-sided Dirichlet kernel $D_n$
satisfies
$$
 \|D_n\|_{L^{q'}(\mathbb T)}
 \asymp_q n^{1/q},
 \qquad 1<q<2.
$$
Repeating the pairing argument leading to
\eqref{block} on $\mathbb T$, with the modulated
Dirichlet kernels associated with consecutive blocks,
we obtain
$$
 \left(\sum_i n_i\right)^{2/q}
 \lesssim_q \mathsf A_q^2\sum_i n_i^{2/q},
$$
where $n_i$ are the cardinalities of these blocks
and $\mathsf A_q$ is the corresponding upper square
function bound.
Thus the same obstruction holds on $\mathbb T$.
As in the nonperiodic case, the lower estimate
for $p>2$ would imply the upper estimate at the
conjugate exponent.
Sufficiency follows from
Proposition~\ref{prop:lacunary-torus}.
\end{proof}

Suppose that the successive interval lengths on each
half-line are nondecreasing away from the origin.
Then the intervals with lengths in $[h,2h)$ form
a consecutive block on each side.
Consequently, \eqref{block} shows that the property
$\mathrm{LP}(q)$ for any one $1<q<2$ implies
\eqref{eq:lengths}.
For $q>2$, we first apply the sign argument above
to obtain the upper estimate at the conjugate
exponent.
The possible presence of one additional interval
containing the origin does not affect the finiteness
of $B(\cI)$.
Thus, for such partitions, the property
$\mathrm{LP}(q)$ for some $q\ne2$, $1<q<\infty$,
is equivalent to condition \eqref{eq:lengths}.

\begin{example}\label{ex:same-lengths}
There exist two locally finite partitions of $\R$
with the same interval lengths, which are pairwise
distinct and tend to infinity on both half-lines.
One partition satisfies the conclusions of
Theorems~\ref{newkurtz}--\ref{dyadicweighted},
whereas the other has the Littlewood--Paley
property only at $p=2$.
\end{example}

\begin{proof}
Starting at zero, we place intervals of lengths
$2^{2n}$ on the right and $2^{2n-1}$ on the left,
$n\ge1$.
For $2^m\le n<2^{m+1}$, $m\ge0$, we split the
right-hand interval of length $2^{2n}$ into two
intervals of lengths
$$
 d_n=2^m+\varepsilon_n,\qquad
 e_n=2^{2n}-d_n,\qquad
 \varepsilon_n=\frac14+\frac1{8(n+1)}.
$$
All these lengths are positive.
The fractional parts of the $d_n$ are pairwise
distinct and lie in $(1/4,1/2)$, those of the
$e_n$ are pairwise distinct and lie in $(1/2,3/4)$,
and the remaining interval lengths are distinct
integers.
Hence all interval lengths are pairwise distinct.
Moreover, only finitely many intervals have lengths
below any given bound.

The original partition $\mathcal P$ satisfies
$B(\mathcal P)=1$.
The weighted refinement argument in
Example~\ref{ex:perfect-partition} applies verbatim,
since each interval of $\mathcal P$ is split into
at most two subintervals.
Thus the resulting partition satisfies the
conclusions of
Theorems~\ref{newkurtz}--\ref{dyadicweighted}.

For the other arrangement, we place all intervals
of lengths $d_n$ in index order on the positive
half-line and alternate the intervals of lengths
$e_n$ and $2^{2n-1}$, $n\ge1$, on the negative
half-line, proceeding outwards from the origin.
Both sums of lengths diverge.
For every $m\ge0$, the positive half-line contains
a block of $2^m$ consecutive intervals with lengths
in $[2^m,2^{m+1})$.
The preceding block argument shows that this
partition has the property $\mathrm{LP}(p)$
only at $p=2$.
By Theorem~\ref{abs2} and duality, neither of the
unweighted multiplier inclusions for $V_1$ and
$V_2$ holds for any $1<p<\infty$, $p\ne2$.
\end{proof}

\appendix
\section{An alternating projection and the
Littlewood--Paley property}\label{app:fournier-lp}

The equivalence of conditions \textup{(ii)} and
\textup{(iv)} in Theorem~\ref{abs2} concerns the
multiplier inclusion for the entire class $V_1(\cI)$.
For an individual symbol, even one whose value
changes at every endpoint of $\cI$, the range of
exponents for which it is a Fourier multiplier
can be strictly larger than the range of exponents
for which $\cI$ has the Littlewood--Paley property.

The construction below is motivated by an example
of John Fournier. His projection onto alternate
positive dyadic blocks of $\Z$ is bounded on
$L^p(\mathbb T)$ for every $1<p<\infty$ but fails
to be of weak type $(1,1)$; see Edwards and Gaudry
\cite[\S7.5, pp.~146--147]{EG}.

\begin{proposition}\label{prop:fournier-lp}
For each $1<q<2$, there exists a locally finite
partition $\cI$ of $\R$ into bounded intervals
with the following properties. 
If $(I_j)_{j\in\Z}$ is an enumeration of the
intervals of $\cI$ in their order from left to right
and $U:=\bigcup_{j\in\Z}I_{2j}$, then
$$
 \{p\in(1,\infty):\mathbf1_U\in\mathcal M_p(\R)\}
 =(q,q'),
$$
whereas
$$
 \{p\in(1,\infty):\cI\text{ has }\mathrm{LP}(p)\}
 =\{2\}.
$$
More precisely, the upper square function estimate
fails for every $1<p<2$, and the lower square
function estimate fails for every $2<p<\infty$.
For a suitable choice of the indexing, the test functions
in both cases can be chosen with Fourier transforms compactly
supported in the union of the interiors of the intervals
on which $\mathbf1_U$ vanishes.
\end{proposition}

The same multiplier range is obtained for any
symbol taking two distinct values $a,b\in\mathbb C$
alternately on the intervals of $\cI$, since,
after interchanging $a$ and $b$ if necessary,
such a symbol is of the form
$b+(a-b)\mathbf1_U$.

\begin{proof}
Let $r:=q'$. We first construct a strictly increasing
sequence of integer powers of two $(N_j)_{j\ge1}$,
with $N_j\ge2^j$, and sets
$H_j\subseteq\{0,\ldots,N_j-1\}$ satisfying
\begin{equation}\label{eq:fournier-selection}
 \#H_j\ge\tfrac12(\log N_j)N_j^{2/r},
 \qquad
 \sup_{j\ge1}\Lambda_t(H_j)<\infty
 \quad(2<t<r).
\end{equation}
In addition, setting $L_j:=N_j/2^j$, we require that
\begin{equation}\label{eq:fournier-subblocks}
 H_j\cap[kL_j,(k+1)L_j)\ne\emptyset
 \qquad(0\le k<2^j).
\end{equation}

We use a random selection estimate from the proof
of Theorem~1 in Bourgain's paper \cite{Bourgain},
applied to the exponential system
$\{e(k\,\cdot):0\le k<N\}$ on $\mathbb T$.
Fix $2<t<\infty$ and let $S_N\subseteq\{0,\ldots,N-1\}$
be obtained by selecting each integer independently
with probability $N^{2/t-1}$. Then there exist constants
$C_t<\infty$ and $c_t>0$, independent of $N$, such that
$$
 \mathbb P\bigl(\Lambda_t(S_N)\le C_t\bigr)\ge c_t.
$$
See \cite[proof of Theorem~1, (3.21) on p.~239 and the
estimate following (3.31) on p.~241]{Bourgain}, and
\cite[Section~5, pp.~243--244]{Bourgain} for $t\ge4$.
For all $t>2$, the probability bound also follows by applying
\cite[Theorem~19.3.7, (19.129)]{Talagrand} to the cosine
and sine systems and using Markov's inequality.

For sufficiently large $N$, consider a random subset
$H$ of $\{0,\ldots,N-1\}$ obtained by selecting each
element independently with probability
$$
 \delta_N:=(\log N)N^{2/r-1}.
$$
For each fixed $2<t<r$, we claim that
$$
 \mathbb P\bigl(\Lambda_t(H)\le C_t\bigr)\to1
 \qquad(N\to\infty).
$$
Indeed, for any fixed positive integer $L$, the union
of $L$ independent samples $H^{(1)},\ldots,H^{(L)}$
obtained in this way has selection probability
$$
 1-(1-\delta_N)^L\le L\delta_N\le N^{2/t-1}
$$
for all sufficiently large $N$.
By coupling and the monotonicity of $\Lambda_t$
with respect to set inclusion, we obtain
$$
 \mathbb P\left(
 \Lambda_t\left(\bigcup_{\ell=1}^L H^{(\ell)}\right)
 \le C_t\right)\ge c_t.
$$
On this event, each of the $L$ samples satisfies
the same bound. By independence,
$$
 \mathbb P\bigl(\Lambda_t(H)\le C_t\bigr)^L\ge c_t.
$$
Consequently,
$$
 \liminf_{N\to\infty}
 \mathbb P\bigl(\Lambda_t(H)\le C_t\bigr)
 \ge c_t^{1/L}.
$$
Letting $L\to\infty$, we obtain the asserted
convergence.

We choose a strictly increasing sequence
$(t_\ell)_{\ell\ge1}$ in $(2,r)$ converging to $r$.
For each fixed $j$, the bounds
$\Lambda_{t_\ell}(H)\le C_{t_\ell}$,
$1\le\ell\le j$, hold simultaneously with
probability tending to one as $N\to\infty$.
The same is true of the cardinality bound
$\#H\ge\tfrac12N\delta_N$, by Chebyshev's inequality,
since
$$
 \mathbb E(\#H)=N\delta_N,\qquad
 \Var(\#H)\le N\delta_N.
$$
Moreover, for $N$ an integer power of two with
$N\ge2^j$, the probability that $H$ misses at least
one of the $2^j$ consecutive subblocks of length
$N/2^j$ is at most
$$
 2^j(1-\delta_N)^{N/2^j}
 \le2^j\exp(-N\delta_N/2^j)\to0.
$$
Thus, at each stage $j$, we can choose an integer
power of two $N_j\ge2^j$, sufficiently large and
greater than $N_{j-1}$ if $j\ge2$, and a set $H_j$
satisfying the cardinality bound in
\eqref{eq:fournier-selection},
\eqref{eq:fournier-subblocks}, and
$$
 \Lambda_{t_\ell}(H_j)\le C_{t_\ell}
 \qquad(1\le\ell\le j).
$$
Given $2<t<r$, we choose $\ell$ such that $t<t_\ell$.
By the monotonicity of the $L^t(\mathbb T)$ norms,
$$
 \Lambda_t(H_j)\le\Lambda_{t_\ell}(H_j)
 \le C_{t_\ell}\qquad(j\ge\ell).
$$
Since the remaining sets $H_1,\ldots,H_{\ell-1}$
are finite, this proves \eqref{eq:fournier-selection}.

We now construct a periodic Fourier projection
with the prescribed range of boundedness. Set
$$
 F:=\bigcup_{j\ge1}(N_j+H_j),
 \qquad K:=2F\cup(-2F),
$$
where $2F:=\{2n:n\in F\}$.
Since the $N_j$ are distinct integer powers of two,
the sets $N_j+H_j$ lie in distinct dyadic blocks.
For any finite family of trigonometric polynomials
$P_j$ with spectra contained in $N_j+H_j$, the
dyadic Littlewood--Paley inequality on $\mathbb T$
and the triangle inequality in $L^{t/2}(\mathbb T)$
give
\begin{align*}
 \left\|\sum_jP_j\right\|_t
 &\lesssim_t
 \left\|\left(\sum_j|P_j|^2\right)^{1/2}\right\|_t\\
 &\le\left(\sum_j\|P_j\|_t^2\right)^{1/2}\\
 &\le\left(\sup_j\Lambda_t(H_j)\right)
       \left(\sum_j\|P_j\|_2^2\right)^{1/2}.
\end{align*}
By \eqref{eq:fournier-selection} and Plancherel's
identity, $\Lambda_t(F)<\infty$ for $2<t<r$.
Since integer dilation and reflection preserve
the $L^t(\mathbb T)$ norms, we have
$$
 \Lambda_t(2F)=\Lambda_t(-2F)=\Lambda_t(F).
$$
Using the triangle inequality and the
Cauchy--Schwarz inequality, and noting that
$2F$ and $-2F$ are disjoint, we obtain
\begin{equation}\label{eq:fournier-lambda}
 \Lambda_t(K)\le\sqrt2\,\Lambda_t(F)<\infty
 \qquad(2<t<r).
\end{equation}

Write $\mathcal M_p(\mathbb T)$ for the space of Fourier multiplier sequences on $L^p(\mathbb T)$.
Let $P_K$ denote the periodic Fourier projection with symbol $\mathbf1_K$. For every trigonometric
polynomial $f$ and $2<t<r$, we have
$$
 \|P_Kf\|_t
 \le\Lambda_t(K)\|P_Kf\|_2
 \le\Lambda_t(K)\|f\|_2
 \le\Lambda_t(K)\|f\|_t.
$$
By density, duality and Plancherel's theorem,
$$
 \mathbf1_K\in\mathcal M_p(\mathbb T)
 \qquad(q<p<q').
$$

To prove failure of boundedness at $q$, we recall
that the one-sided Dirichlet kernel
$$
 D_N(x):=\sum_{k=0}^{N-1}e(kx)
$$
satisfies
$$
 \|D_N\|_{L^s(\mathbb T)}
 \asymp_s N^{1-1/s}
 \qquad(1<s<\infty).
$$
Set $f_j(x):=e(2N_jx)D_{N_j}(2x)$.
Then
$$
 \|f_j\|_q=\|D_{N_j}\|_q
 \lesssim_q N_j^{1/r},
$$
whereas
$$
 g_j(x):=P_Kf_j(x)
 =\sum_{h\in H_j}e(2(N_j+h)x).
$$
In particular, $\|g_j\|_2=(\#H_j)^{1/2}$ and,
by \eqref{eq:fournier-lambda},
$$
 \|g_j\|_t\le\Lambda_t(K)(\#H_j)^{1/2}
 \qquad(2<t<r).
$$
We fix $t\in(2,r)$ and let $\theta\in(0,1)$ satisfy
$1/2=\theta/q+(1-\theta)/t$.
By H\"older's inequality,
$$
 \|g_j\|_2\le\|g_j\|_q^\theta
                  \|g_j\|_t^{1-\theta},
$$
and hence
$\|g_j\|_q\gtrsim_{q,t,K}(\#H_j)^{1/2}$.
Consequently, by \eqref{eq:fournier-selection},
$$
 \frac{\|P_Kf_j\|_q}{\|f_j\|_q}
 \gtrsim_{q,t,K}
 \frac{(\#H_j)^{1/2}}{N_j^{1/r}}
 \gtrsim\sqrt{\log N_j}\to\infty.
$$
Thus $P_K$ is unbounded on $L^q(\mathbb T)$
and, by duality, on $L^{q'}(\mathbb T)$.
Interpolation with the $L^2(\mathbb T)$ bound
excludes all exponents outside $[q,q']$.

We now pass from the torus to the line. Set
$$
 U:=\bigcup_{n\in K}[n,n+1).
$$
If $\mathbf1_K\in\mathcal M_p(\mathbb T)$,
then Jodeit's extension theorem
\cite[Theorem~(3.7), p.~223]{Jodeit} gives
$\mathbf1_U(\,\cdot+\tfrac12)\in\mathcal M_p(\R)$.
By translation invariance of the multiplier norm,
$\mathbf1_U\in\mathcal M_p(\R)$. Conversely, suppose that $\mathbf1_U\in\mathcal M_p(\R)$.
The translated symbol $\mathbf1_U(\,\cdot+\tfrac12)$
is constant in a neighbourhood of each $n\in\Z$,
with value $\mathbf1_K(n)$. Hence de Leeuw's restriction
theorem \cite[Proposition~3.3]{deLeeuw}, in the form
stated in \cite[Theorem~(4.1), p.~224]{Jodeit}, yields
$\mathbf1_K\in\mathcal M_p(\mathbb T)$.
Consequently,
$$
 \{p\in(1,\infty):\mathbf1_U\in\mathcal M_p(\R)\}
 =(q,q').
$$

It remains to construct the partition $\cI$ and
determine the range of exponents for which it has
the Littlewood--Paley property.
Since $K\subseteq2\Z$ is unbounded in both directions,
we can enumerate its elements as $(b_\ell)_{\ell\in\Z}$
in strictly increasing order. Set
$$
 I_{2\ell}:=[b_\ell,b_\ell+1),
 \qquad
 I_{2\ell+1}:=[b_\ell+1,b_{\ell+1}),
 \qquad\ell\in\Z.
$$
Since $b_{\ell+1}-b_\ell\ge2$, these intervals
form a locally finite partition $\cI$ of $\R$
into bounded intervals of positive length, and
$$
 U=\bigcup_{\ell\in\Z}I_{2\ell}.
$$

We fix $j\ge1$ and put $M:=2^j$, so that $L_j=N_j/M$.
For $0\le k<M$, set
$$
 \xi_k:=2N_j+2kL_j-\tfrac12.
$$
Since $K\subseteq2\Z$ and $2N_j+2kL_j$ is an even
integer, each interval
$(\xi_k-\tfrac12,\xi_k+\tfrac12)$ is contained
in the interior of an interval of $\cI$ on which
$\mathbf1_U$ vanishes.
Moreover, by \eqref{eq:fournier-subblocks},
we can choose $h_k\in H_j\cap[kL_j,(k+1)L_j)$.
For $0\le k<M-1$, we have
$$
 \xi_k<2N_j+2h_k<\xi_{k+1}.
$$
Since $2N_j+2h_k\in K$, the frequencies $\xi_k$
belong to distinct intervals of $\cI$ on which
$\mathbf1_U$ vanishes.

We choose a nonzero Schwartz function $\eta$ with
$\operatorname{supp}\widehat\eta\subset(-1/4,1/4)$
and, for $0<\varepsilon\le1$, set
$$
 u_\varepsilon(x):=
 \eta(\varepsilon x)e(\xi_0x)D_M(2L_jx)
 =\sum_{k=0}^{M-1}\eta(\varepsilon x)e(\xi_kx).
$$
The Fourier transforms of the individual summands
are compactly supported in the interiors of distinct
intervals of $\cI$ on which $\mathbf1_U$ vanishes.
Hence
$$
 S^{\cI}u_\varepsilon(x)
 =\sqrt M\,|\eta(\varepsilon x)|.
$$
By the periodic averaging identity
\eqref{eq:periodic-averaging} and the invariance
of the $L^p(\mathbb T)$ norm under integer dilation,
we obtain
$$
 \lim_{\varepsilon\downarrow0}
 \frac{\|S^{\cI}u_\varepsilon\|_p}
      {\|u_\varepsilon\|_p}
 =\frac{\sqrt M}{\|D_M\|_{L^p(\mathbb T)}}
 \asymp_p M^{1/p-1/2}.
$$
Letting $j\to\infty$, we conclude that the upper
square function estimate fails for $1<p<2$,
whereas the lower one fails for $2<p<\infty$.
For $p=2$, the two norms are equal by Plancherel's
theorem. Thus $\cI$ has the Littlewood--Paley
property precisely at $p=2$.
\end{proof}

\section*{Disclosure of AI assistance}

The author formulated the original results on lacunary interval lengths and the general strategy of their proofs. OpenAI's Astra 6.2 model was used to refine the arguments and to explore extensions leading to the criteria for arrangements of prescribed lengths.

\end{document}